\documentclass[11pt]{article}\usepackage{siamcompat}
\usepackage{amsmath,amssymb}
\crefformat{equation}{(#2#1#3)}
\crefmultiformat{equation}{(#2#1#3)}{ and~(#2#1#3)}{, (#2#1#3)}{ and~(#2#1#3)}
\crefrangeformat{equation}{(#3#1#4)--(#5#2#6)}
\crefname{lemma}{Lemma}{Lemmas}
\crefname{proposition}{Proposition}{Propositions}
\crefname{definition}{Definition}{Definitions}
\crefname{corollary}{Corollary}{Corollaries}
\crefname{remark}{Remark}{Remarks}
\crefname{appendix}{Appendix}{Appendices}

\IfFileExists{booktabs.sty}{\usepackage{booktabs}}{\newcommand{\toprule}{\hline}\newcommand{\midrule}{\hline}\newcommand{\bottomrule}{\hline}}

\newsiamremark{remark}{Remark}
\newcommand{\R}{\mathbb R}
\newcommand{\dd}{\,\mathrm d}
\newcommand{\cN}{\mathcal N}
\DeclareMathOperator{\Ima}{Im}
\DeclareMathOperator{\Rea}{Re}
\DeclareMathOperator{\dist}{dist}
\DeclareMathOperator{\supp}{supp}
\DeclareMathOperator{\Arg}{Arg}

\headers{High-frequency stability in the presence of caustics}{Y. Wang and D. Liao}

\title{Stability of the inverse medium problem at a single high frequency in the presence of caustics}

\author{Yanbo Wang\thanks{Independent researcher, Shanghai, China. \texttt{ybwang@fudan.edu.cn}}\quad Dan Liao\thanks{Lightupsoft Pty Ltd., Adelaide 5085, Australia. \texttt{liaodan@gmail.com}}}

\makeatletter\@ifundefined{nolinenumbers}{}{\AtBeginDocument{\nolinenumbers}}\makeatother
\begin{document}
\maketitle

\begin{abstract}
We study the inverse medium problem for the three-dimensional Helmholtz equation, in which the refractive index is recovered from point-source fields measured at one high frequency on a sphere surrounding the medium. The rays may form caustics, so that several rays can join a source and a receiver. The media are smooth with uniform bounds on their derivatives, homogeneous near the sphere, and satisfy an explicit nontrapping condition. For two such media whose data differ by less than a small multiple of the reciprocal frequency, we prove two stability estimates in $L^2$. If the difference of the media is controlled in $C^1$ by its $L^2$ norm, the estimate is of Lipschitz type with a frequency-independent constant. Without this assumption we obtain an estimate of H\"older type, with exponent arbitrarily close to one and a remainder of any prescribed negative power of the frequency. Both estimates extend to full-aperture far-field data. In two dimensions, by contrast, it is known that uniform algebraic stability can fail for high-frequency data alone when conjugate points are present. The proof uses Gaussian beams, which remain valid at caustics, to reduce the problem to the inversion of a geodesic X-ray transform. A numerical example near a fold caustic is included.
\end{abstract}



\section{Introduction}\label{sec:intro}

This paper is concerned with the stability of the inverse medium problem for the Helmholtz equation, in which the refractive index of an inhomogeneous medium is to be determined from measurements of the wave field outside the medium. Problems of this kind arise in ultrasound tomography, nondestructive testing and exploration geophysics. Since the resolution of the reconstruction improves with the frequency, one uses waves that are short compared with the size of the medium. If the contrast is strong, the medium may then act as a lens, so that rays focus and form caustics and a receiver may record several arrivals from the same source. We ask how stably the refractive index is determined by such data and how the stability depends on the frequency.

Let $n$ be a refractive index in $\R^3$ that is equal to one outside a ball of radius less than one centered at the origin. For a source point $y$ and a frequency $k>0$, let $G(\cdot,y;k)$ be the outgoing Green function, that is, the solution of
\[
\Delta_xG+k^2n^2(x)\,G=-\delta_y\quad\text{in }\R^3
\]
that satisfies the Sommerfeld radiation condition. The data are the values $G(\xi,\eta;k)$ for distinct points $\xi,\eta$ of the unit sphere at one large frequency $k$, and the problem is to determine $n$.

It is well known that the problem is severely ill-posed at a fixed frequency. In three dimensions, logarithmic stability estimates for near-field and far-field data were proved by Isaev and Novikov \cite{IN13}, with constants that depend on the frequency. Nagayasu, Uhlmann and Wang \cite{NUW13} followed the dependence on $k$ explicitly for the Dirichlet-to-Neumann map. Their estimate, in a negative Sobolev norm, is the sum of a logarithmic term, which decreases as $k$ grows, and a Lipschitz term whose constant contains the factor $\exp(Ck^2)$. For the Schr\"odinger equation with a potential that does not depend on the frequency, for which the rays are straight lines, Ammari, Bahouri, Dos Santos Ferreira and Gallagher \cite{ABDG13} considered data at one high frequency and bounded a weighted norm of the low-frequency part of the difference of two potentials by the difference of the data, up to a remainder that decreases as the frequency grows. For data at many frequencies we refer to the review by Bao, Li, Lin and Triki \cite{BLLT15}, to \cite{BT20} for the inverse medium problem in one dimension, and to \cite{BZZ26} for the inverse potential problem in two and three dimensions.

When the frequency is high, the field is governed by the rays of the metric $n^2\dd x^2$, and the inverse medium problem becomes related to travel time tomography and lens rigidity, that is, to the determination of a metric from its travel times or from its lens data. The latter consist of the travel times and the scattering relation, which maps the point and direction at which a ray enters the domain to the point and direction at which it leaves. For the wave equation, Bao and Zhang \cite{BZ14} showed that two velocity fields have the same scattering relation if their dynamical Dirichlet-to-Neumann maps are sufficiently close, even in the presence of caustics. Stefanov, Uhlmann and Vasy \cite{SUV16b} obtained a local version of this result for the rays seen by measurements on a part of the boundary, and in \cite{BZ17} Bao and Zhang proved stability for the lens rigidity problem near a nontrapping metric that satisfies a fold-regularity condition. At a large fixed frequency, Uhlmann and Wang \cite{UW24} determined a potential on a known simply connected three-dimensional manifold of nonpositive curvature with strictly convex boundary, and Ma, Sahoo and Salo \cite{MSS24} treated the same problem by means of Gaussian beams for nontrapping metrics whose geodesic X-ray transform is stably invertible. More recently, Ceki\'c, Krupchyk, Sahoo and Uhlmann \cite{CKSU} proved that the Dirichlet-to-Neumann map at a large fixed frequency determines the lens data of a nontrapping metric. They also showed, uniformly over a class of metrics that agree near the boundary, that the lens data of two metrics differ by at most $Ck^{-1/2}$ if the suitably normalized difference of the maps is below a threshold. This bound improves with the frequency, but at a given frequency it does not tend to zero with the difference of the data.

The scattering matrix has been studied in the same regime. Ingremeau \cite{Ing} proved that the semiclassical scattering matrix of a compactly supported nontrapping potential maps a Gaussian state, up to small errors, to a Gaussian state located at the image point of the classical scattering map. Nicoleau \cite{Nic} used this to show, in dimension at least three, that two such potentials satisfying a virial condition coincide if the norm of the difference of their scattering matrices does not tend to 2, its largest possible value. This is a statement about a fixed pair of potentials in the high-frequency limit, not an estimate at a given frequency.

The work closest to ours is that of Qiu, Xu, Zhao and Zhao \cite{QXZZ26}, who studied the recovery of the refractive index in two dimensions from multifrequency far-field data. When the data are given from a fixed low frequency up to $K$, they proved a Lipschitz estimate with a remainder that decreases in $K$, and conjugate points, and hence caustics, are allowed. For simple metrics they obtained optimal estimates at a single high frequency. They also showed that the low frequencies cannot be dropped in general: there are nontrapping media with conjugate points for which no uniform algebraic estimate holds, even if the data are given on the whole interval $[K^\beta,K]$ with $0<\beta<1$ fixed and $K\to\infty$. We ask whether in dimension three data at a single high frequency are sufficient when caustics are present.

In this paper we show that this is the case for a class of media if the difference of the data is small. We prove stability estimates at all sufficiently high frequencies, with constants independent of the frequency. The media are smooth with uniformly bounded derivatives and homogeneous near the measurement sphere, which avoids technical complications at the boundary. They satisfy a nontrapping condition of the virial type used in \cite{Nic}, which does not exclude caustics. The data are regarded as the kernel of an integral operator on the sphere, and the operators of two such media are assumed to differ in the operator norm on $L^2$ by less than a small multiple of the reciprocal frequency. This is a condition on the data only, and we do not assume a priori that the two media are close to each other or to a reference medium. If the $C^1$ norm of the difference of the media is at most a fixed multiple of its $L^2$ norm, for instance if this difference belongs to a given finite-dimensional space, then its $L^2$ norm is bounded by a constant times the difference of the data. Without this restriction we obtain an estimate of H\"older type, with an exponent arbitrarily close to one and a remainder of any prescribed negative power of the frequency. The same estimates hold for full-aperture far-field data.

Our approach is based on Gaussian beams. These are approximate solutions concentrated near a single ray, and they remain valid when the ray passes through a caustic, so that we can work with individual rays even if several of them join a source and a receiver. As in \cite{CKSU}, we send a beam into the medium and observe it where the ray leaves. The phase of the observed field contains the travel time along the ray, and by comparing the phases for the two media we obtain, to leading order, the integral of the difference of the refractive indices along the ray. The phase difference is determined only up to an integer multiple of $2\pi$, but this integer is constant on the connected set of incident rays and vanishes for a ray that misses the inhomogeneity. In this way the problem is reduced to the inversion of a geodesic X-ray transform, for which we use the local result of Uhlmann and Vasy \cite{UV}. That the two media are close to each other, which is needed to compare the phases, follows from the assumption on the data by compactness and the lens rigidity theorem of Stefanov, Uhlmann and Vasy \cite{SUV}. For this reason our constants are not explicit. The dimension enters through these two results, which are proved in dimension three and higher. In dimension two, Stefanov \cite{Ste26} has recently proved lens rigidity and the injectivity of the geodesic X-ray transform for nontrapping surfaces with strictly convex boundary, also in the presence of conjugate points. The proof of the stability estimate in \cite{UV}, however, relies on an ellipticity property that fails in dimension two.

The main difficulty is that in a Lipschitz estimate all errors have to become small together with the difference of the media, however small this difference is, whereas the error bound for the beam approximation in a single medium depends only on the frequency. We therefore test both fields at the exit point and in the exit direction of the ray in the first medium. This cancels the first-order contribution from the displacement of the endpoint, and we estimate separately how the approximation error varies with the medium. When the difference of the media is very small compared with the wavelength, we use instead an integral identity for the difference of the fields.

The rest of the paper is organized as follows. In \cref{sec:setting} we introduce the class of media and state the main result. After some estimates for the outgoing solution in \cref{sec:prelim}, it is proved in \cref{sec:caustic}, and far-field data are treated in \cref{sec:far}. A numerical example is presented in \cref{sec:num}, followed by some concluding remarks in \cref{sec:concl}. The more technical parts of the proof are given in the appendices.

Throughout, $C$ and $c$ denote positive constants that depend only on the class of media, unless stated otherwise, and may change from line to line. We write $\Arg z\in(-\pi,\pi]$ for the principal value of the argument, while $\arg z$ denotes an argument determined modulo $2\pi$, or a continuous branch where this is stated.

\section{Problem formulation and main result}\label{sec:setting}

\subsection{Media and data}
Let $\Omega=B_1$, $\Omega_0=B_{r_0}$ with $0<r_0<1$, and $\Omega'=B_2$, all balls being centered at the origin. The larger ball $\Omega'$ is needed for the resolvent estimates. For a refractive index $n$ we write $g_n=n^2\dd x^2$ and call the geodesics of $g_n$ the rays of the medium. We use the following two conditions, in which $m\ge2$ is an integer and $M,n_-,\mu>0$.
\begin{itemize}
\item[(B)] $n\in C^m(\R^3)$, $\|n\|_{C^m(\R^3)}\le M$, $n\ge n_-$, and $n\equiv1$ outside $\Omega_0$.
\item[(NT)] $2n^2+x\cdot\nabla(n^2)\ge\mu$ in $\R^3$.
\end{itemize}

\begin{definition}\label[definition]{def:classinf}
Let $(M_j)_{j\ge0}$ be a sequence of positive numbers, $n_->0$ and $\mu>0$. We denote by $\cN^\infty=\cN^\infty((M_j),n_-,\mu)$ the set of functions $n\in C^\infty(\R^3)$ such that $n\ge n_-$, $n\equiv1$ outside $\Omega_0$, $\|n\|_{C^j(\R^3)}\le M_j$ for all $j\ge0$, and {\rm(NT)} holds.
\end{definition}

For radial media (NT) is the Herglotz condition $(rn)'>0$, and for the Helmholtz equation it is the form taken by the virial condition of \cite{Nic}. Condition (NT) implies that every ray leaves $\Omega'$ in a uniformly bounded time, but media in $\cN^\infty$ may have conjugate points, and an example is given in \cref{sec:num}. The class contains, for instance, the members of a bounded subset of $1+V$, with $V\subset C_c^\infty(\Omega_0)$ finite dimensional, that satisfy $n\ge n_-$ and (NT), if the numbers $M_j$ are suitably chosen. Quantities that belong to a medium $n_i$, $i=1,2$, carry the index $i$.

The data $G(\xi,\eta;k)$, $\xi,\eta\in\partial\Omega$, $\xi\ne\eta$, are the kernel of the single-layer operator
\[
\mathcal S_k\varphi(\xi):=\int_{\partial\Omega}G(\xi,\eta;k)\varphi(\eta)\dd S(\eta),\qquad\xi\in\partial\Omega,
\]
which is therefore known from the measurements. We measure the difference of the data by
\[
\delta_k:=\|\mathcal S_k^{(1)}-\mathcal S_k^{(2)}\|_{L^2(\partial\Omega)\to L^2(\partial\Omega)} .
\]

\subsection{Main result}
The following theorem, which will be proved in \cref{sec:caustic}, bounds the difference of two media in $\cN^\infty$ by the difference $\delta_k$ of their data.

\begin{theorem}\label{thm:cmain}
There is $\epsilon_1>0$, depending only on $\cN^\infty$, with the following properties.
\begin{itemize}
\item[(a)] \emph{(Lipschitz stability.)} For every $\Lambda>0$ there are $k(\Lambda)$ and $C_\Lambda$, depending only on $\cN^\infty$ and $\Lambda$, such that if $n_1,n_2\in\cN^\infty$ satisfy $\|n_1-n_2\|_{C^1(\R^3)}\le\Lambda\|n_1-n_2\|_{L^2(\Omega)}$, and if $k\ge k(\Lambda)$ and $k\delta_k\le\epsilon_1$, then
\[
\|n_1-n_2\|_{L^2(\Omega)}\le C_\Lambda\,\delta_k .
\]
In particular, for such pairs and $k\ge k(\Lambda)$, $\delta_k=0$ forces $n_1=n_2$, in agreement with the classical uniqueness theorem for the inverse medium problem at a fixed frequency; see \cite{CK}.
\item[(b)] \emph{(H\"older-type estimate with a remainder.)} For every $\vartheta\in(0,1)$ and $\sigma>0$ there are $k(\vartheta,\sigma)$ and $C$, depending only on $\cN^\infty$, $\vartheta$ and $\sigma$, such that for all $n_1,n_2\in\cN^\infty$ and all $k\ge k(\vartheta,\sigma)$ with $k\delta_k\le\epsilon_1$,
\[
\|n_1-n_2\|_{L^2(\Omega)}\le C\bigl(\delta_k^{\,1-\vartheta}+k^{-\sigma}\bigr).
\]
\end{itemize}
\end{theorem}

For media as in part (a), the theorem shows that their distance is at most a multiple of $k^{-1}$ as soon as $k\delta_k\le\epsilon_1$. The assumption made in that part excludes sequences of differences $n_1-n_2$ which, after division by their $L^2$ norms, oscillate or concentrate at smaller and smaller scales, and for this reason no remainder is needed. No corresponding bound is required for the higher derivatives. In part (b) there is a loss in the exponent, since derivatives are lost in the inversion of the X-ray transform.

\begin{remark}\label[remark]{rem:cmain}
For potentials in a fixed metric, a stability estimate under an assumption similar to that in part (a) is outlined in \cite[Remark 5.1]{MSS24}. There the rays do not depend on the unknown, while here they are determined by the refractive index itself. The stability estimate for lens rigidity in \cite{BZ17} requires a fold-regularity assumption and an orthogonality condition with respect to a finite-dimensional space. Neither is needed here, since we invert the X-ray transform directly instead of using a stability estimate for lens rigidity.
\end{remark}

\section{Estimates for the outgoing solution}\label{sec:prelim}
In this section we collect two estimates for the outgoing solution, which require only (B) and (NT) and will be used to bound the error of the Gaussian beam approximation. Let $R(k)F=\mathcal R_n F$ denote the outgoing solution of $(\Delta+k^2n^2)u=-F$, and write $R_i(k)=\mathcal R_{n_i}$ for the medium $n_i$. The free resolvent $\mathcal R_{\rm free}$ is convolution with $\Phi_k(x)=e^{ik|x|}/(4\pi|x|)$. The following estimate is due to Graham, Pembery and Spence \cite{GPS}.

\begin{lemma}[resolvent estimate]\label[lemma]{lem:res}
Let $n$ satisfy {\rm(B)} and {\rm(NT)}. There is $C_R$, depending only on $\mu$ and $M$, such that for $k\ge1$ and $F\in L^2$ supported in $\overline{\Omega'}$,
\begin{equation}\label{res}
\|\nabla R(k)F\|_{L^2(\Omega')}+k\,\|R(k)F\|_{L^2(\Omega')}\le C_R\|F\|_{L^2}.
\end{equation}
\end{lemma}

This is \cite[Theorem 2.19(ii) and Remark 2.21]{GPS} in the full-space case with $A=I$, where the ball in that estimate is taken slightly larger than $\Omega'=B_2$. The coefficient called $n$ there is $n^2$ here, and the condition there reads $2n+x\cdot\nabla n\ge\mu$ with explicit constants.

For the values of the field on $\partial\Omega$ we also need a pointwise bound. Put $V=k^2(n^2-1)$, and let $u=\mathcal R_n(F+F_0)$, where $F$ is bounded and supported in $\overline{\Omega'}$ and $F_0\in L^2(\Omega_0)$. The identity
$u=\mathcal R_{\rm free}(F+F_0+Vu)$ and \eqref{res} then give, for $k\ge1$ and $r_0<\varrho\le1$,
\begin{equation}\label{ptwise}
 \|u\|_{L^\infty(\Omega)}+k^{-1}\|\nabla u\|_{L^\infty(\partial B_\varrho)}
 \le C_{\varrho} k(\|F\|_\infty+\|F_0\|_2).
\end{equation}
Indeed, the free kernel $e^{ik|x-z|}/(4\pi|x-z|)$ is uniformly locally square integrable and $\|Vu\|_2\le Ck(\|F\|_\infty+\|F_0\|_2)$. In the gradient, the term in $F$ is bounded by local integrability of $C(k/|x-z|+|x-z|^{-2})$, while $F_0$ and $Vu$ are supported in $\overline{\Omega_0}$, at distance at least $\varrho-r_0$ from $\partial B_\varrho$.

\section{Proof of \texorpdfstring{Theorem~\ref{thm:cmain}}{the main theorem}}\label{sec:caustic}

Let $f=n_1-n_2$, which is supported in $\overline{B_{r_0}}$. We put $\epsilon_*=(1-r_0)/2$ and $r_0'=1-\epsilon_*$. The incoming data that we use form the set
\[
 \mathcal P=\{(\eta_0,\zeta_0):\eta_0\in\partial\Omega,\ \zeta_0\in T_{\eta_0}\partial\Omega,\ |\zeta_0|\le r_0'\},
\]
where $\zeta_0$ is the tangential component of the unit direction in which a ray enters $\Omega$ at $\eta_0$. For $(\eta_0,\zeta_0)\in\mathcal P$ let $\gamma_1(\eta_0,\zeta_0)$ be the ray of $n_1$ with these incoming data, and let $X_1f(\eta_0,\zeta_0)=\int_{\gamma_1}f\dd s$, with Euclidean arc length. The proof of part (b) consists of two steps, namely an estimate of $X_1f$ by the data and the inversion of the X-ray transform. They lead to the two inequalities
\begin{equation}\label{eq:chain}
\begin{aligned}
\sup_{\mathcal P}|X_1f|&\le C\bigl(\delta_k+k^{-1}\|f\|_{C^2}+k^{-3/2}\|f\|_{C^{m''}}+\|f\|_{C^1}^2\bigr),\\
\|f\|_{L^2(\Omega)}&\le C\|X_1f\|_{H^{N_*+1}(\mathcal P)},
\end{aligned}
\end{equation}
where $m''=35$ is the number of derivatives that we need in order to compare the beams of the two media, the integer $N_*$ depends only on the class, and the first inequality requires that $k$ be large and $k\delta_k\le\epsilon_1$. To prove it, we first show that, for all incoming data, the beams in the two media leave at nearly the same point and in nearly the same direction. By lens rigidity $f$ is then small, and we can compare the phases at the exit. The second inequality is proved by layer stripping, and part (b) follows by interpolation, where the smallness of $f$ allows us to absorb the quadratic term. Part (a) is proved in \cref{sec:aproof}.

\subsection{Compactness and ray geometry}\label{sec:raygeom}
We first show that the class is compact and that (NT) controls the rays. Every $n\in\cN^\infty$ satisfies (B) for every $m$, with $M=M_m$. Since the class $\cN^\infty$ is bounded in every $C^{j+1}$, the supports of $n-1$ lie in $\overline{\Omega_0}$ and the defining conditions are closed, it is compact in every $C^j$ by the Arzel\`a--Ascoli theorem.

To define the scattering relation of a medium $n$, we write $g=g_n$. For $\eta_0\in\partial\Omega$ and a tangent vector $\zeta_0$ with $|\zeta_0|<1$, let $\omega_-=\zeta_0-\sqrt{1-|\zeta_0|^2}\,\nu(\eta_0)$ be the corresponding inward unit direction, where $\nu$ is the outward unit normal. The ray issued from $(\eta_0,\omega_-)$ leaves $\Omega$ after travel time $L(\eta_0,\zeta_0)$ at the exit point $y_1$, and $\zeta_1$ denotes the tangential component of its exit direction $\omega_1$. The map $\Sigma:(\eta_0,\zeta_0)\mapsto(y_1,\zeta_1)$ is the scattering relation.

Rays are parametrized by travel time, and we write $p=n^2\dot x$ and $n_{\max}=\sup n$. Condition (NT) has the following consequences.

\begin{lemma}\label[lemma]{lem:nt}
Let $n$ satisfy {\rm(B)} and {\rm(NT)}. Then:
\begin{itemize}
\item[(i)] along every ray, $\frac{\dd}{\dd t}(x\cdot p)=\frac{2n^2+x\cdot\nabla(n^2)}{2n^2}\ge\frac{\mu}{2n_{\max}^2}$; hence $x\cdot p$ is strictly increasing, the set of times at which a ray lies in $B_R$ is an interval, and its length (in travel time) is at most $4Rn_{\max}^3/\mu$;
\item[(ii)] the Euclidean spheres $\{|x|=r\}$, $0<r\le1$, are strictly convex with respect to $g$.
\end{itemize}
\end{lemma}

\begin{proof}
From $\dot x=p/n^2$, $\dot p=\nabla n/n$ and $|p|=n$ we get $\frac{\dd}{\dd t}(x\cdot p)=1+x\cdot\nabla n/n$, and (i) follows since $|x\cdot p|\le Rn_{\max}$ in $B_R$. Assertion (ii) is \cite[Proposition 6.1]{SUV}, by which, with $\mathsf c=1/n$, the spheres are strictly convex for $g=\mathsf c^{-2}\dd x^2$ if and only if $\mathsf c-x\cdot\nabla \mathsf c>0$, that is, $n+x\cdot\nabla n>0$.
\end{proof}

Thus (NT) gives a quantitative nontrapping property and also the foliation by strictly convex hypersurfaces used in \cite{SUV}. By (i) with $R=2$, every ray issued from $\partial\Omega$ spends travel time at most $T_*:=8M_0^3/\mu$ in $B_2$.

\subsection{Wave packets}\label{sec:packets}
For $(\eta_0,\zeta_0)$ and $(y,\zeta)$ with $\zeta_0,\zeta$ tangential and $|\zeta_0|\le1-\epsilon_*$, $|\zeta|\le1$, consider the boundary wave packets
\[
\phi^{\rm in}_{\eta_0,\zeta_0}(\eta)=e^{ik\zeta_0\cdot(\eta-\eta_0)}e^{-k|\eta-\eta_0|^2/2},\qquad \phi^{\rm out}_{y,\zeta}(\xi)=e^{ik\zeta\cdot(\xi-y)}e^{-k|\xi-y|^2/2}.
\]
We test the operator $\mathcal S_k$ with these packets, an idea taken from \cite{CKSU}, where the packets enter a boundary integral identity for the Dirichlet-to-Neumann maps. The normalized pairing is
\[
P_k[n](\eta_0,\zeta_0;y,\zeta)=k^{2}\,\langle\mathcal S_k\phi^{\rm in}_{\eta_0,\zeta_0},\,\phi^{\rm out}_{y,\zeta}\rangle_{L^2(\partial\Omega)} .
\]
Since $\|\phi^{\rm in}\|_{L^2}\|\phi^{\rm out}\|_{L^2}\le Ck^{-1}$, we have $|P_k[n_1]-P_k[n_2]|\le Ck\delta_k$. We denote by $u$ the field generated by $\phi^{\rm in}$, that is, the outgoing extension of $\mathcal S_k\phi^{\rm in}$ to $\R^3$. It solves the Helmholtz equation on both sides of $\partial\Omega$ and is continuous across $\partial\Omega$, while its exterior normal derivative minus the interior one equals $-\phi^{\rm in}$. For this reason there will be two beams starting at $\eta_0$, one entering $\Omega$ and one leaving to the exterior.

The incoming packet launches a Gaussian beam along the ray with the given initial point and direction. Such a beam has the form $e^{ik\tau}(a_0+k^{-1}a_1+\cdots)$ near a ray $\gamma$. The phase $\tau$ is real on $\gamma$ and has positive imaginary part away from it, and $\tau$ and the amplitudes $a_j$ are determined by their Taylor polynomials in the directions transverse to $\gamma$, the transverse jets. We shall use Ralston's construction \cite{Ral} in the following form.

\begin{proposition}[Gaussian beams]\label[proposition]{prop:beam}
Let $n\in\cN^\infty$, let $\gamma:[0,T]\to\R^3$ be a ray, so that $\dot x=p/n^2$, $\dot p=\nabla n/n$ and $|p|=n$, and let $N_1\ge2$ be an integer. Suppose that a Taylor polynomial of order $N_1+1$ of the phase is prescribed at $\gamma(0)$ such that $\tau(\gamma(0))\in\R$, $\nabla\tau(\gamma(0))=p(0)$, the eikonal equation $\nabla\tau\cdot\nabla\tau=n^2$ with the bilinear dot product holds at $\gamma(0)$ to order $N_1$, and $\Ima D^2\tau(\gamma(0))$ is positive definite on $p(0)^\perp$. Suppose also that transverse amplitude jets of degrees $d_j=N_1-2j$ with $a_0(\gamma(0))\ne0$ are prescribed there, where terms of negative degree are omitted, and set $a_{-1}=0$. Let the tube $U_\delta$ consist of the normal disks $x=\gamma(t)+Y$, $Y\perp\dot\gamma(t)$, $|Y|<\delta$, $0\le t\le T$, where the parts of the tube that overlap when $\gamma$ intersects itself, called its branches, are counted separately, and let $\dist(x,\gamma)=|Y|$ on each disk. If a neighborhood of an endpoint is needed, the ray is first extended past it, and the transport equations with it. Then on $U_\delta$ there are smooth $\tau$ and $a_0,\dots,a_{\lfloor N_1/2\rfloor}$ such that
\begin{itemize}
\item[(i)] $\tau(\gamma(t))=\tau(\gamma(0))+t$ and $\nabla\tau(\gamma(t))=p(t)$, and $M(t):=D^2\tau(\gamma(t))$ satisfies $M\dot\gamma\in\R^3$ and $\Ima M(t)\ge c_M$ on $\dot\gamma(t)^\perp$; consequently $\Ima\tau(x)\ge c\,\dist(x,\gamma)^2$ in $U_\delta$;
\item[(ii)] $|n^2-(\nabla\tau)^2|\le C\,\dist(x,\gamma)^{N_1+1}$, and the transport equations $2\nabla\tau\cdot\nabla a_j+\Delta\tau\,a_j=i\Delta a_{j-1}$ hold on $\gamma$ through degree $d_j-1$ when $d_j\ge1$;
\item[(iii)] $a_0(\gamma(t))=a_0(\gamma(0))\exp\bigl(-\frac12\int_0^t n^{-2}\Delta\tau(\gamma(t'))\dd t'\bigr)\ne0$.
\end{itemize}
Since $k^{1-j}\dist(x,\gamma)^{d_j}e^{-ck\dist(x,\gamma)^2}\le Ck^{1-N_1/2}$, the function $v=e^{ik\tau}\sum_{2j\le N_1}a_jk^{-j}$ satisfies $|(\Delta+k^2n^2)v|\le C\,k^{2-(N_1+1)/2}$ in $U_\delta$ for $k\ge1$. The constants $\delta,c,c_M,C$ depend only on $\|n\|_{C^m}$ with $m\ge N_1+6$, on $n_-$, on $T$, and on bounds and positivity constants of the initial data.
\end{proposition}

The construction is classical, and in \cref{sec:appB} we only explain why the positivity of $\Ima M$ is preserved along the ray through caustics and why the constants are uniform over the class of media and the initial data.

We now split the pairing $P_k[n]$ into three parts. Let $|\zeta_0|\le1-\epsilon_*$, and let $\gamma_\pm$ be the rays issued from $\eta_0$ in the directions $\omega_\pm=\zeta_0\pm\sqrt{1-|\zeta_0|^2}\,\nu(\eta_0)$. By \cref{lem:nt}(i), the ray $\gamma_-$ enters $\Omega$, leaves it at the exit point $y_1$ after travel time $L(\eta_0,\zeta_0)$ and does not return, while $\gamma_+$ is a straight line outside $\Omega$. Along $\gamma_\pm$ we use the Gaussian beams $v_\pm=e^{ik\tau_\pm}\sum_{2j\le N_1}a_j^\pm k^{-1-j}$ of \cref{prop:beam}. Their Taylor data at $\eta_0$ are determined order by order from $\phi^{\rm in}$ by the eikonal and transport equations and the jump of the normal derivative across $\partial\Omega$. They depend smoothly on $(\eta_0,\zeta_0)$ and, since $n=1$ near $\partial\Omega$, not on the medium. In particular $a_0^\pm(\eta_0)=i/(2\sqrt{1-|\zeta_0|^2})$. We take $N_1=21$ throughout, which is sufficient for the remainder estimates below and has not been optimized.

The two beams are combined into an approximation $w$ of $u$ as follows. All choices are the same for all media, since we shall have to compare the approximations for two media. Along a ray $\gamma$ with unit tangent $\mathsf t=\dot\gamma/|\dot\gamma|$ we use the normal coordinates
\begin{equation}\label{eq:frame}
 x=\Psi(t,\mathsf y)=\gamma(t)+\mathsf y^1\mathsf e_1(t)+\mathsf y^2\mathsf e_2(t),\qquad \dot{\mathsf e}_a=-(\mathsf e_a\cdot\dot{\mathsf t})\,\mathsf t,
\end{equation}
where $(\mathsf e_1,\mathsf e_2)$ is an orthonormal frame of $\dot\gamma(t)^\perp$ whose initial value depends only on the incoming data. The phases and amplitudes are Taylor polynomials in $\mathsf y$. On each branch we set $\psi_\pm=\psi_0(|\mathsf y|)$, with a single smooth radial cutoff that equals one for $|\mathsf y|\le\delta/2$ and is supported in $|\mathsf y|<\delta$, where the tube radius $\delta$ is the same for all media in $\cN^\infty$. We also fix $\chi\in C_c^\infty(B_2)$ equal to one on $B_{3/2}$.

The two beams agree on $\partial\Omega$ near $\eta_0$ only up to a small error. We remove it by a correction $H_0$, a smooth extension of $(\psi_+v_+-\psi_-v_-)|_{\partial\Omega}$ to the exterior side that is supported near $\eta_0$ and vanishes inside $\Omega$. Only the parts of the two branches with $t$ near $0$ are used here, even if the ray leaves close to $\eta_0$. The approximate solution is
\begin{equation}\label{eq:wapprox}
w=\chi\bigl(\psi_-v_-\mathbf 1_-+\psi_+v_+\mathbf 1_+\bigr)-H_0 ,
\end{equation}
where $\mathbf 1_-$ removes the part of the tube of $\gamma_-$ with $t$ near $0$ that lies outside $\Omega$, and $\mathbf 1_+$ the part of the tube of $\gamma_+$ with $t$ near $0$ that lies inside $\Omega$.

On $\partial\Omega$ we have $w=\psi_-v_-$, which is the sum $w^{\rm dir}+w^{\rm ex}$ of the contributions of the parts of the tube of $\gamma_-$ near the entry point $\eta_0$ and near the exit point $y_1$. Let $\tau_{-,{\rm T}}$ be the Taylor polynomial of $\tau_-$ at $\eta_0$ of order $N_1+1$, and let $a^-_{\rm T}$ be obtained from $a^-=\sum_ja_j^-k^{-1-j}$ by taking the Taylor polynomial of order $d_j$ in each term. We take $\psi_{\eta_0}(\eta)=\chi_0(|\eta-\eta_0|^2)$ with a single smooth profile, equal to $1$ near $\eta_0$ and supported in a neighborhood of $\eta_0$ so small that $\psi_-=1$ and $\Ima\tau_{-,{\rm T}}\ge|\eta-\eta_0|^2/4$ there. We define
\begin{equation}\label{eq:Pparts}
\begin{aligned}P^{\rm dir}_k(\eta_0,\zeta_0;y,\zeta)&:=k^2\bigl\langle\psi_{\eta_0}a^-_{\rm T}e^{ik\tau_{-,{\rm T}}},\phi^{\rm out}_{y,\zeta}\bigr\rangle_{L^2(\partial\Omega)},\\ B_k[n](\eta_0,\zeta_0;y,\zeta)&:=k^2\bigl\langle w^{\rm ex},\phi^{\rm out}_{y,\zeta}\bigr\rangle_{L^2(\partial\Omega)},\end{aligned}
\end{equation}
\begin{equation}\label{eq:edef}
e_k[n](\eta_0,\zeta_0;y,\zeta):=P_k[n](\eta_0,\zeta_0;y,\zeta)-P^{\rm dir}_k(\eta_0,\zeta_0;y,\zeta)-B_k[n](\eta_0,\zeta_0;y,\zeta).
\end{equation}
Here $P^{\rm dir}_k$ comes from the incoming packet itself and does not depend on the medium, while $B_k[n]$ is carried by the beam to the exit point. The remainder $e_k[n]$ collects the Taylor remainder near $\eta_0$ and the error $u-w$ of the approximation.

The next lemma shows that $B_k[n]$ is concentrated near the exit data $\Sigma(\eta_0,\zeta_0)$, where its leading term contains the factor $e^{ikL}$, and that $e_k[n]$ is small.

\begin{lemma}[wave-packet lemma]\label[lemma]{lem:packet}
Let $n\in\cN^\infty$ and $|\zeta_0|\le1-\epsilon_*$, and let $B_k[n]$ and $e_k[n]$ be defined by \cref{eq:Pparts,eq:edef}. There are $c_*,C,k_*>0$, depending only on $\cN^\infty$, such that for $k\ge k_*$ and all $(y,\zeta)$
\[
\bigl|B_k[n](\eta_0,\zeta_0;\Sigma(\eta_0,\zeta_0))\bigr|\ge c_*,\qquad
\bigl|B_k[n](\eta_0,\zeta_0;y,\zeta)\bigr|\le C\,e^{-c_*k\,\dist((y,\zeta),\Sigma(\eta_0,\zeta_0))^2}+Ck^{-1/2},
\]
and $|e_k[n](\eta_0,\zeta_0;y,\zeta)|\le Ck^{-3}$. Moreover, $\arg B_k[n](\eta_0,\zeta_0;\Sigma(\eta_0,\zeta_0))\equiv kL(\eta_0,\zeta_0)+\alpha_0+O(k^{-1/2})\pmod{2\pi}$ with $\alpha_0$ independent of $k$. The tangential exit momentum satisfies $|\zeta_1|\le\max(r_0,|\zeta_0|)$, and in the interior we have, for $k\ge k_*$,
\begin{equation}\label{eq:interr}
 \|u-w\|_{L^2(\Omega_0)}\le Ck^{-6}.
\end{equation}
\end{lemma}

To prove this in \cref{sec:appB}, we treat the pairing as in \cite[Sections 3--5]{CKSU}. Up to small errors, the function $w$ of \cref{eq:wapprox} solves the transmission problem satisfied by $u$, and the resolvent estimate of \cref{lem:res} and a nonstationary phase argument for the cutoff $\chi$ in the Euclidean exterior then show that $u-w=O(k^{-4})$ on $\partial\Omega$. Up to $O(k^{-1/2})$, the part $B_k[n]$ is a complex Gaussian integral at the exit point, whose modulus gives the two bounds and whose phase gives $kL+\alpha_0$ modulo $2\pi$.

\subsection{A threshold estimate}\label{sec:threshold}
By \cref{lem:packet} the part $B_k[n_1]$ is bounded below at the exit data of the first medium. If the data are close, the same is true for $B_k[n_2]$ there, and hence the exit data of the two media differ by at most $O(k^{-1/2})$, as in the proof of \cite[Theorem 1.2]{CKSU}. The two indices are then uniformly close by compactness and lens rigidity.

\begin{proposition}\label[proposition]{prop:threshold}
There are $\epsilon_{\rm c}>0$, $k_0>0$ and a function $\kappa(k)\to0$ depending only on $\cN^\infty$ such that for $n_1,n_2\in\cN^\infty$,
\begin{equation}\label{eq:small}
 k\ge k_0,\quad k\delta_k\le\epsilon_{\rm c}
 \quad\Longrightarrow\quad \|n_1-n_2\|_{L^2(\Omega)}\le\kappa(k).
\end{equation}
\end{proposition}

\begin{proof}
\emph{Step 1: the scattering relations are close.} Fix $(\eta_0,\zeta_0)$ with $|\zeta_0|\le r_0$, and let $\varsigma_i=\Sigma_i(\eta_0,\zeta_0)$. Since $P^{\rm dir}_k$ is the same for both media, it follows from \cref{eq:edef} and \cref{lem:packet} that $P_k[n_1]-P_k[n_2]=B_k[n_1]-B_k[n_2]+O(k^{-3})$. At $(y,\zeta)=\varsigma_1$ we have $|B_k[n_1]|\ge c_*$ and $|B_k[n_2]|\le Ce^{-c_*k|\varsigma_1-\varsigma_2|^2}+Ck^{-1/2}$, while $|P_k[n_1]-P_k[n_2]|\le C\epsilon_{\rm c}$. We choose $\epsilon_{\rm c}$ with $C\epsilon_{\rm c}\le c_*/4$ and take $k\ge k_0$ with $k_0$ so large that the remainders are at most $c_*/4$. Then $Ce^{-c_*k|\varsigma_1-\varsigma_2|^2}\ge c_*/2$, that is,
\[
|\Sigma_1(\eta_0,\zeta_0)-\Sigma_2(\eta_0,\zeta_0)|\le C\,k^{-1/2}.
\]
This bound holds on $\{|\zeta_0|\le r_0\}$. The incoming directions with $|\zeta_0|>r_0$ correspond, up to grazing directions, to chords tangent to spheres of radius $r>r_0$. Such a chord is a straight line in the shell $r_0<|x|<1$ at distance larger than $r_0$ from the origin, so that it does not meet $\overline{B_{r_0}}$ and is the same for the two media. Thus $\Sigma_1=\Sigma_2$ there, and $d_\Sigma(n_1,n_2):=\sup|\Sigma_1-\Sigma_2|$, taken over all incoming data, is at most $Ck^{-1/2}$.

\emph{Step 2: uniform smallness.} Put
\[
 \omega(t)=\sup\{\|n-\tilde n\|_{C^2(\overline\Omega)}:
 n,\tilde n\in\cN^\infty,\ d_\Sigma(n,\tilde n)\le t\}.
\]
We claim that $\omega(t)\to0$ as $t\downarrow0$. Otherwise, by compactness, there are pairs with $d_\Sigma\to0$ which converge in every $C^j$ to distinct indices. For $|\zeta_0|\le r_0$ the travel times are uniformly bounded and the outward normal velocity at exit is at least $\sqrt{1-r_0^2}$, so that, by continuous dependence of the flow and the implicit function theorem, the exit data converge uniformly on this compact set. As the other chords are unchanged, the limiting scattering relations agree. Moreover, both speeds equal one near the strictly convex boundary, and by \cref{lem:nt}(ii) the ball without the origin is foliated by strictly convex spheres. Hence the limits coincide by \cite[Theorem 1.4 and Corollary 6.1]{SUV}, a result that only requires the scattering relations to agree and makes no assumption on the travel times. This is a contradiction. Step 1 now gives \eqref{eq:small} with $\kappa(k)=|\Omega|^{1/2}\omega(Ck^{-1/2})$.
\end{proof}

\subsection{The phase formula}\label{sec:caustic-lin}
The X-ray transform of $f$ will be obtained from the argument of the quotient of the two pairings, from which the direct term has been subtracted. At a single frequency this argument is known only modulo $2\pi$, and we fix the multiple of $2\pi$ by continuation from a ray that does not meet $\overline{\Omega_0}$.

In this subsection $n_1,n_2\in\cN^\infty$, and $c_*$ is the constant of \cref{lem:packet}, while $k_*$ is at least the one given there and is increased whenever necessary. All constants, including $k_*$, depend only on $\cN^\infty$.

Let $\mathcal Q_k[n]=P_k[n]-P^{\rm dir}_k$, which equals $B_k[n]+e_k[n]$ by \cref{eq:edef}. Since $P^{\rm dir}_k$ cancels in differences, $\mathcal Q_k[n_1]-\mathcal Q_k[n_2]=P_k[n_1]-P_k[n_2]$ and $|\mathcal Q_k[n_1]-\mathcal Q_k[n_2]|\le Ck\delta_k$. We now fix the threshold $\epsilon_1$ of \cref{thm:cmain}. We require that $\epsilon_1\le\epsilon_{\rm c}$, with $\epsilon_{\rm c}$ from \cref{prop:threshold}, and that $C\epsilon_1\le c_*/8$, where $C$ is the constant in the last bound. Then $\epsilon_1$ depends only on $\cN^\infty$.

For given incoming data $(\eta_0,\zeta_0)$ let $L_i$ be the travel time and $\varsigma_i=(y_i,\zeta_i)$ the exit data of $n_i$. From now on the index of $y_i$ and $\zeta_i$ refers to the medium. We evaluate both pairings at the exit data $\varsigma_1$ of the first medium. If each medium were tested at its own exit, the travel times would contribute $k(L_1-L_2)$ to the phase difference, which contains the endpoint term $k\zeta_1\cdot(y_1-y_2)$ of first order in $f$. At the common point this term cancels, and to first order in $f$ the part of the phase difference proportional to $k$ is $k$ times the integral of $f$ along $\gamma_1$. In \cite{CKSU} the phase is compared with the difference of the travel times, and the bound for the error contains a term of order $k^{-1/2}$ that does not decrease with the difference of the data. Here we need errors that become small together with $f$ or $\delta_k$, and we therefore have to estimate how the remainder of the beam approximation changes with the medium.

\begin{lemma}[phase formula]\label[lemma]{lem:phase}
Let $n_1,n_2\in\cN^\infty$, $k\ge k_*$ and $k\delta_k\le\epsilon_1$, and let $m''=35$. For $(\eta_0,\zeta_0)\in\mathcal P$ let $\varsigma_1=\Sigma_1(\eta_0,\zeta_0)$ and $\mathcal Q_i=\mathcal Q_k[n_i](\eta_0,\zeta_0;\varsigma_1)$. Then $|\mathcal Q_i|\ge c_*/4$, and the principal value $\mathcal A_{\rm ph}:=\Arg(\mathcal Q_1/\mathcal Q_2)$ satisfies $|\mathcal A_{\rm ph}|\le Ck\delta_k$ and
\[
\mathcal A_{\rm ph}=k\,X_1f+\Theta,\qquad|\Theta|\le C\bigl(\|f\|_{C^2}+k^{-1/2}\|f\|_{C^{m''}}+k\|f\|_{C^1}^2+k^{-2}\delta_k\bigr)\quad\text{on }\mathcal P .
\]
Consequently
\begin{equation}\label{eq:xray}
\sup_{\mathcal P}|X_1f|\le C\bigl(\delta_k+k^{-1}\|f\|_{C^2}+k^{-3/2}\|f\|_{C^{m''}}+\|f\|_{C^1}^2\bigr).
\end{equation}
\end{lemma}

For the proof we have to compare the beams of the two media, and we begin with their coefficients at equal times.

\begin{lemma}[comparison of the beam coefficients]\label[lemma]{lem:coef}
Let $n_1,n_2\in\cN^\infty$, $f=n_1-n_2$ and $(\eta_0,\zeta_0)\in\mathcal P$. For $i=1,2$ let $\Psi_i$ be the coordinates \cref{eq:frame} along the ray $\gamma_{-,i}$ of $n_i$, defined for $0\le t\le T_*$ and $|\mathsf y|\le\delta$, and let $\mathsf c_i(t)$ be the vector of the coefficients of the Taylor polynomials in $\mathsf y$ of the phase $\tau_-$ and of the amplitudes $a_j^-$, $2j\le N_1$, for the medium $n_i$. For every integer $r\ge0$ there is $C$, depending only on $\cN^\infty$ and $r$, such that
\begin{equation}\label{eq:coefflip}
\|\Psi_1-\Psi_2\|_{C^r}+\|\mathsf c_1-\mathsf c_2\|_{C^r([0,T_*])}\le C\|f\|_{C^{N_1+5+r}} .
\end{equation}
\end{lemma}

No smallness of $f$ is assumed here. We also need that the remainder $e_k[n]$ is smaller than the main term by a factor $k^{-1}$ in its dependence on the medium.

\begin{lemma}[Lipschitz dependence of the beam remainder]\label[lemma]{lem:elip}
Let $n_1,n_2\in\cN^\infty$, $f=n_1-n_2$, and let $e_k[n]$ be defined by \cref{eq:edef}, with the common choice of beams and cutoffs specified in \cref{sec:packets}. There is $C$, depending only on $\cN^\infty$, such that for $k\ge k_*$, $(\eta_0,\zeta_0)\in\mathcal P$ and all $(y,\zeta)$,
\[
\bigl|e_k[n_1](\eta_0,\zeta_0;y,\zeta)-e_k[n_2](\eta_0,\zeta_0;y,\zeta)\bigr|\le C\,k^{-1}\,\|f\|_{C^{m''}},\qquad m''=35 .
\]
\end{lemma}

Both lemmas are proved in \cref{sec:appC}. For the second one we use that the difference of the errors $u_i-w_i$ of the two media solves a Helmholtz equation whose sources are the differences of the beam errors and of the cutoff terms, together with $k^2(n_1^2-n_2^2)(u_2-w_2)$. In common coordinates along the rays, each source is bounded by a power of $k$ times $\|f\|_{C^{m''}}$, and the gain $k^{-1}$ comes from the resolvent estimate and nonstationary phase.

\begin{proof}[Proof of \cref{lem:phase}]
\emph{Step 1: structure of $\mathcal Q_i$.} In this step we write $B_k[n]$ near the exit point as an explicit Gaussian factor times $1+\rho_k$, and we estimate $\rho_k$ together with its dependence on the medium. We suppress the incoming data $(\eta_0,\zeta_0)$ from the notation. For a medium $n$ we write $L_n$ and $(y_n,\zeta_n)$ for the travel time and the exit data. We use orthogonal coordinates in the tangent plane at $y_n$, so that $\xi(t)=(t,\sqrt{1-|t|^2})$, $y=\xi(d)$ and $\zeta=(z,-z\cdot d/\sqrt{1-|d|^2})$, and we write $\delta\zeta=z-\zeta_n$, where $\zeta_n$ also denotes the two components of the exit momentum in this plane. The offset of the test packet from the exit data, scaled by $\varepsilon=k^{-1/2}$, is denoted by $W=(D,Z)=(d,\delta\zeta)/\varepsilon$, and $\mathfrak b$ stands for the traces of $\tau_-$ and $\psi_-a_j^-$ in the exit chart, measured in $C^4$. We consider $|W|\le C_0$ with a constant $C_0$ which is specified in Step 2. If we remove the constant phase $k(L_n+z\cdot d)$ from the integral $B_k[n]$ in \cref{eq:Pparts} and substitute $t=\varepsilon s$, the powers of $k$ cancel. Let $J_\varepsilon(s)$ be the integrand obtained in this way, including the surface density. Its leading term is
\[
 J_0=a_0^-(y_n)\exp\bigl(i s^\top\tilde M s/2-iZ\cdot s-|s-D|^2/2\bigr),
\]
where $\tilde M$ is the Hessian of the phase trace at zero. By \cref{prop:beam}(i) and the transversality $|\zeta_n|\le r_0'$ of \cref{lem:packet}, $\Ima\tilde M$ is uniformly positive. We denote by $F_k$ the integral of $J_\varepsilon$ over the exit chart and by $F_0$ the Gaussian integral of $J_0$ over $\R^2$. Thus
\[
 B_k[n](y,\zeta)=e^{ik(L_n+z\cdot d)}F_k(\mathfrak b;W),\qquad
 F_k=F_0(1+\rho_k),\qquad
 F_0=\frac{2\pi a_0^-(y_n)e^{-q(W)}}{\sqrt{\det(I-i\tilde M)}} ,
\]
where the second relation defines $\rho_k$ and where $q(W)=(|D|^2-(D-iZ)^\top(I-i\tilde M)^{-1}(D-iZ))/2$. The matrix $I-i\tilde M$ has real part at least $I$. After a congruence that reduces its real part to the identity, it takes the form $I+iH$ with $H$ real symmetric. The two factors $1+i\lambda_j(H)$ have arguments strictly between $-\pi/2$ and $\pi/2$, and this fixes the square root with positive real part.

The error in this formula has to be estimated for differences as well. The exponent of $J_\varepsilon$ differs from that of $J_0$ by three terms. The first is the Taylor remainder
$\frac{i\varepsilon}2\int_0^1(1-u)^2\partial^3(\tau_-\circ\xi)(u\varepsilon s)[s,s,s]\dd u$
of the beam phase. The second comes from the normal component of the test momentum and is at most $C\varepsilon |D|(|s|^2+|D|^2)$, and the third comes from the distance $|\xi-y|$, which is measured in the tangent plane instead of on the sphere, and is at most $C\varepsilon^2(|s|+|D|)^4$. If $J'_\varepsilon$ and $J_0'$ are formed with other data $\mathfrak b',W'$, then the corresponding differences are bounded by $C\varepsilon(1+|s|)^N\Delta_0$ for some fixed $N$, where
$\Delta_0=\|\mathfrak b-\mathfrak b'\|_{C^4}+|W-W'|$. This follows from Taylor's formula, since $\zeta_n$ is the linear coefficient of the phase trace. The amplitude is treated in the same way, with errors $O(\varepsilon(1+|s|))$ and $O(\varepsilon(1+|s|)\Delta_0)$.

To compare the two integrands we use the identity
$e^E-e^{E_0}=(E-E_0)\int_0^1e^{uE+(1-u)E_0}\dd u$
for the two exponents $E,E_0$, whose real parts are both at most $-c|s|^2$ on the exit chart. Subtracting the corresponding identities for two sets of data and using the same formula on the interpolated exponentials, we obtain
\[
 |J_\varepsilon-J_0|\le C\varepsilon(1+|s|)^N e^{-c|s|^2},\qquad
 |(J_\varepsilon-J_0)-(J_\varepsilon'-J_0')|
 \le C\varepsilon\Delta_0(1+|s|)^N e^{-c|s|^2}.
\]
The cutoff is supported inside a fixed chart, outside which the leading Gaussian and its differences satisfy these bounds by exponential decay. Integrating and dividing by $F_0$, which is Lipschitz and bounded away from zero on $|W|\le C_0$, we obtain
\begin{equation}\label{eq:rhoklip}
 |\rho_k|\le Ck^{-1/2},\qquad
 |\rho_k(\mathfrak b;W)-\rho_k(\mathfrak b';W')|\le Ck^{-1/2}\Delta_0 .
\end{equation}

\emph{Step 2: lower bounds and $|\mathcal A_{\rm ph}|$.} We first note that $\mathcal Q_i$ is continuous on $\mathcal P$. Indeed, the direct term has a cutoff of fixed profile and Taylor coefficients at entry that depend smoothly on the incoming data, and the packets in $L^2$ and the exit map are continuous as well. By \cref{lem:packet}, $|B_k[n_1](\varsigma_1)|\ge c_*$ and $|e_k[n_1]|\le Ck^{-3}$, and therefore $|\mathcal Q_1|\ge c_*/2$ for $k\ge k_*$. The choice $C\epsilon_1\le c_*/8$ now gives $|\mathcal Q_1-\mathcal Q_2|\le|\mathcal Q_1|/4$ and $|\mathcal Q_2|\ge|\mathcal Q_1|-C\epsilon_1\ge c_*/4$. Consequently $|\mathcal Q_1/\mathcal Q_2-1|\le Ck\delta_k$, and the left side is also at most $1/3$. The quotient thus lies in the right half-plane, so that the principal value $\mathcal A_{\rm ph}$ is continuous on $\mathcal P$ and $|\mathcal A_{\rm ph}|\le Ck\delta_k$. For $i=1,2$ let $\mathfrak b_i$, $d_i$, $z_i$ and $W_i$ be the quantities of Step 1 for the medium $n_i$ and the common test packet $(y,\zeta)=\varsigma_1$. Thus $d_1=0$ and $W_1=0$, while $W_2$ is the scaled offset of $\varsigma_1$ from the exit data $\varsigma_2$ of the second medium. The upper bound of \cref{lem:packet} gives $|B_k[n_2](\varsigma_1)|\le Ce^{-c_*k|\varsigma_1-\varsigma_2|^2}+Ck^{-1/2}$, and since $|\mathcal Q_2|\ge c_*/4$, this shows that $|W_2|\le C_0$ with a constant $C_0$ depending only on $\cN^\infty$.

\emph{Step 3: decomposition of the argument.} From Step 1 we obtain
\[
\mathcal A_{\rm ph}\equiv k\bigl(L_1-L_2-\zeta_1\cdot(y_1-y_2)\bigr)+\Theta_1+\Theta_2+\Theta_3+\Theta_4\pmod{2\pi},
\]
with $\Theta_1=\arg\frac{a_0^-}{\sqrt{\det}}\big|_{\mathfrak b_1}-\arg\frac{a_0^-}{\sqrt{\det}}\big|_{\mathfrak b_2}$, $\Theta_2=\Ima q_{\mathfrak b_2}(W_2)$ and $\Theta_3=\Arg(1+\rho_k(\mathfrak b_1;0))-\Arg(1+\rho_k(\mathfrak b_2;W_2))$. The term $\Theta_4$ collects the contribution of $e_k$ and the difference between tangent-plane coordinates and chords, which is $k\cdot O(|y_1-y_2|^3)$. We estimate the four terms in turn.
\begin{itemize}
\item \emph{The term $\Theta_1$.} By Gronwall's inequality and the uniformly transverse exit we have $|L_1-L_2|+|\Sigma_1-\Sigma_2|\le C\|f\|_{C^1}$, first for small differences by the implicit function theorem and then by boundedness. In view of \cref{prop:beam}(iii) and the initial amplitude $a_0^-(\eta_0)$ given in \cref{sec:packets} we take
$\arg a_0^-=\pi/2-\frac12\Ima\int_0^{L_n}n^{-2}\Delta\tau_-\,\dd t$.
This choice and the determinant branch in Step 1 are invariant under rotations of the tangent frame. Since the Riccati equation for $D^2\tau_-$ along the ray (see \cref{sec:appB}) involves at most second derivatives of the index, it follows that $|\Theta_1|\le C\|f\|_{C^2}$. This bound for the difference of the leading Gaussian phases, known as Gouy phases, does not depend on $k$.
\item \emph{The term $\Theta_2$.} Since $q$ is quadratic, we have $|\Theta_2|\le C|W_2|^2\le Ck\|f\|_{C^1}^2$.
\item \emph{The term $\Theta_3$.} Here we have to bound $\mathfrak b_1-\mathfrak b_2$, that is, to compare the two beams at their respective exit points. By \cref{lem:coef} with $r=5$, the coefficients of the two beams at equal times differ, with their first five time derivatives, by at most $C\|f\|_{C^{N_1+10}}$. Since the exit times differ by $O(\|f\|_{C^1})$ and one more derivative of the coefficients of a single medium is bounded, the same estimate holds at the respective exit times. We identify the tangent planes at $y_1$ and $y_2$ by the rotation of least angle that takes $y_1$ to $y_2$, which differs from the identity by $O(|y_1-y_2|)$. If $\|f\|_{C^1}$ is smaller than a fixed constant, the coordinate maps of the two tubes are uniformly invertible near the exits, and differentiating the identities for their inverses up to order four we get $\|\mathfrak b_1-\mathfrak b_2\|_{C^4}\le C\|f\|_{C^{m''}}$. Otherwise this bound is trivial. By \cref{eq:rhoklip} we have $|\rho_k|\le1/4$ for $k$ large and $|W|\le C_0$, and hence
\[
|\Theta_3|\le2|\rho_k(\mathfrak b_1;0)-\rho_k(\mathfrak b_2;W_2)|\le Ck^{-1/2}\bigl(\|f\|_{C^{m''}}+|W_2|\bigr)\le Ck^{-1/2}\|f\|_{C^{m''}}+C\|f\|_{C^1},
\]
where we used $k^{-1/2}|W_2|\le|\varsigma_1-\Sigma_2|\le C\|f\|_{C^1}$.
\item \emph{The term $\Theta_4$.} The contribution of $e_k$ to $\mathcal A_{\rm ph}$ is $\Ima\bigl[\log(1+e_k[n_1]/B_1)-\log(1+e_k[n_2]/B_2)\bigr]$, where $B_i=B_k[n_i](\varsigma_1)$ satisfies $|B_i|\ge c_*/8$. It is bounded by $C|e_k[n_1]-e_k[n_2]|+C|e_k[n_2]|\,|B_1-B_2|$. By \cref{lem:elip} the first term is at most $Ck^{-1}\|f\|_{C^{m''}}$. In the second term we use $|B_1-B_2|\le|\mathcal Q_1-\mathcal Q_2|+|e_k[n_1]-e_k[n_2]|\le Ck\delta_k+Ck^{-1}\|f\|_{C^{m''}}$ and $|e_k[n_2]|\le Ck^{-3}$. Since $z_2,d_2$ are the projections of $\zeta_1,y_1-y_2$ onto $y_2^\perp$, the geometric part of $\Theta_4$ is
\[
 k(\zeta_1\cdot(y_1-y_2)-z_2\cdot d_2)
 =k(\zeta_1\cdot y_2)\,y_2\cdot(y_1-y_2)=O(k|y_1-y_2|^3),
\]
using $\zeta_1\perp y_1$ and $|y_i|=1$. Altogether,
\[
|\Theta_4|\le Ck^{-1}\|f\|_{C^{m''}}+Ck^{-2}\delta_k+Ck\|f\|_{C^1}^2 .
\]
\end{itemize}

\emph{Step 4: a geometric identity.} It remains to compute the difference of the travel times to first order in $f$. Caustics play no role here, since we only use that the rays depend smoothly on their initial data. Let $\gamma_2$ be the ray of $n_2$ with the same initial point and direction, where $n_1=n_2=1$ near $\eta_0$. Among curves with fixed initial point and free endpoint, the first variation of $\mathcal L_1(c)=\int_cn_1\dd s$ at $\gamma_1$ is the endpoint term $n_1\omega_1\cdot\delta y=\omega_1\cdot\delta y$. The curves $s\mapsto\gamma_i(sL_i)$, $0\le s\le1$, have speeds bounded away from zero by the non-grazing condition and the fixed homogeneous shell. In this parametrization we have $\|\gamma_2-\gamma_1\|_{C^1}\le C\|f\|_{C^1}$ by Gronwall's inequality and the exit time bound, and therefore
\[
\mathcal L_1(\gamma_2)=L_1+\omega_1\cdot(y_2-y_1)+O(\|f\|_{C^1}^2)=L_1+\zeta_1\cdot(y_2-y_1)+O(\|f\|_{C^1}^2),
\]
since $\nu\cdot(y_2-y_1)=O(|y_2-y_1|^2)$ on the sphere. On the other hand, $L_2=\mathcal L_1(\gamma_2)-\int_{\gamma_2}f\dd s$ and $|\int_{\gamma_2}f-\int_{\gamma_1}f|\le C\|f\|_{C^1}^2$. It follows that
\[
L_1-L_2-\zeta_1\cdot(y_1-y_2)=X_1f+\Theta_5,\qquad|\Theta_5|\le C\|f\|_{C^1}^2 .
\]

\emph{Step 5: removing the ambiguity modulo $2\pi$.} We first check that all terms are continuous on $\mathcal P$. The term $\Theta_1$ is defined through continuous branches of $\arg a_0^-$ and $\sqrt{\det}$, while $\Theta_2$, the geometric part of $\Theta_4$ and the term $k\Theta_5$ are explicit continuous functions. Principal values occur only in $\Theta_3$ and in the contribution of $e_k$, where the factors in the logarithms are close to $1$. At the common test point $\varsigma_1$ we put
\[
 \mathsf H_i=e^{ik(L_i+z_i\cdot d_i)}F_0(\mathfrak b_i;W_i),\qquad
 \frac{\mathcal Q_i}{\mathsf H_i}=(1+\rho_k(\mathfrak b_i;W_i))(1+e_k[n_i]/B_i)
 =1+O(k^{-1/2}).
\]
Steps 1 and 2 show that $|\mathsf H_i|$ is bounded below uniformly. Moreover, $\mathsf H_i$ is continuous on $\mathcal P$, because the central amplitude and Hessian vary continuously by their transport equations and orthogonal changes of tangent frame leave $z_i\cdot d_i$, $q$ and the determinant in Step 1 unchanged. Since both factors on the right are uniformly close to one, $\Theta_3$ plus the contribution of $e_k$ to $\Theta_4$ equals
\[
 \Arg(\mathcal Q_1/\mathsf H_1)-\Arg(\mathcal Q_2/\mathsf H_2)
\]
as a real number, and this sum is continuous on $\mathcal P$.

It follows that $\mathcal A_{\rm ph}-kX_1f-\Theta$, with $\Theta=\Theta_1+\cdots+\Theta_4+k\Theta_5$, is continuous and takes values in $2\pi\mathbb Z$. As the disk bundle $\mathcal P$ is connected, this integer is constant, and we determine it on a chord with $r_0<|\zeta_0|<r_0'$. Both indices equal one in a neighborhood of such a chord, so that $\mathsf H_1=\mathsf H_2$, $X_1f=\Theta_1=\Theta_2=\Theta_5=0$ and the geometric term vanishes. On this chord let $\beta=\Arg(\mathcal Q_1/\mathsf H_1)-\Arg(\mathcal Q_2/\mathsf H_2)$. We have $|\beta|<\pi$ for large $k$ because $\mathcal Q_i/\mathsf H_i=1+O(k^{-1/2})$, and as $\mathsf H_1=\mathsf H_2$ this means that $\beta$ is the principal argument of $\mathcal Q_1/\mathcal Q_2$. Thus $\mathcal A_{\rm ph}=\beta=\Theta$ on this chord, so that the integer is zero there and hence on all of $\mathcal P$. The estimate for $\Theta$ follows from Steps 3 and 4, and division by $k$ gives \eqref{eq:xray}.
\end{proof}

\subsection{Layer stripping}\label{sec:strip}
The second inequality of \cref{eq:chain} concerns the inversion of the X-ray transform $X_nh$ of functions $h$ supported in $\overline{B_{r_0}}$ along the rays of a medium $n$, parametrized by their incoming data in $\mathcal P$, and will be applied with $n=n_1$ and $h=f$. The next result is obtained by applying the local estimate of Uhlmann and Vasy \cite{UV} layer by layer to the foliation by the spheres $\{|x|=r\}$, which are strictly convex by \cref{lem:nt}(ii).

\begin{proposition}[layer stripping]\label[proposition]{prop:strip}
Let $n_0\in C^\infty$ satisfy {\rm(B)} and {\rm(NT)}. There are an integer $N_*\ge1$, an integer $N_0$, and $\epsilon_2,C>0$ such that for every $n\in C^\infty$ with $n\equiv1$ outside $\Omega_0$ and $\|n-n_0\|_{C^{N_0}}\le\epsilon_2$ (which then satisfies {\rm(NT)} with $\mu/2$) and every $h\in H^{N_*+1}$ supported in $\overline{B_{r_0}}$,
\[
\|h\|_{L^2(\Omega)}\le C\,\|X_nh\|_{H^{N_*+1}(\mathcal P)},
\]
where $X_nh(\eta_0,\zeta_0)=\int_{\gamma}h\dd s$ and $\gamma$ is the ray of $n$ with incoming data $(\eta_0,\zeta_0)$. For fixed $r_0$, the number $N_*$ depends only on $n_0$.
\end{proposition}

In the proof in \cref{sec:appD} the layers are removed successively from the boundary inward, each by means of finitely many lens-shaped regions. Each layer costs one derivative, which explains the norm of $X_nh$ in the proposition. A small ball around the origin, where the foliation degenerates, is treated with the stability estimate of \cite{SU04} for simple manifolds.

Since $\cN^\infty$ is compact, finitely many of the neighborhoods in \cref{prop:strip} cover it, and the constants can be chosen uniformly on the class.

\begin{corollary}[uniform layer stripping]\label[corollary]{cor:stripunif}
There are an integer $N_*\ge1$ and $C>0$, depending only on $\cN^\infty$, such that $\|h\|_{L^2(\Omega)}\le C\|X_nh\|_{H^{N_*+1}(\mathcal P)}$ for all $n\in\cN^\infty$ and all $h\in H^{N_*+1}$ supported in $\overline{B_{r_0}}$.
\end{corollary}

\subsection{Proof of \texorpdfstring{Theorem~\ref{thm:cmain}(b)}{part (b)}}\label{sec:cproof}
We now combine the two inequalities of \cref{eq:chain}. Since layer stripping requires $N_*+1$ derivatives of $X_1f$ and \cref{eq:xray} controls $X_1f$ only in the maximum norm, we have to interpolate.

\begin{proposition}\label[proposition]{prop:lin}
Let $N_*$ be as in \cref{cor:stripunif}, let $N_2>N_*+1$ and $\theta=(N_*+1)/N_2$. There is $C>0$, depending only on $\cN^\infty$ and $N_2$, such that for all $n_1,n_2\in\cN^\infty$, with $f=n_1-n_2$ and $X_1f$ as in \cref{sec:caustic-lin},
\[
\|n_1-n_2\|_{L^2}\le C\bigl(\sup_{\mathcal P}|X_1f|\bigr)^{1-\theta}\|n_1-n_2\|_{C^{N_2}}^{\theta}.
\]
\end{proposition}

\begin{proof}
By \cref{cor:stripunif} with $n=n_1$ and $h=f$ we have $\|f\|_{L^2}\le C\|X_1f\|_{H^{N_*+1}(\mathcal P)}$, and interpolation gives $\|X_1f\|_{H^{N_*+1}(\mathcal P)}\le C\|X_1f\|_{L^2(\mathcal P)}^{1-\theta}\|X_1f\|_{H^{N_2}(\mathcal P)}^{\theta}$. Since $n_1\in C^{N_2+1}$, the rays $x(t;\eta_0,\zeta_0)$ depend in a $C^{N_2}$ way on their initial data, regardless of caustics. As $f$ vanishes near $\partial\Omega$, the upper limit of integration can be taken to be the constant $T_*+1$, and therefore $\|X_1f\|_{H^{N_2}(\mathcal P)}\le C\|f\|_{C^{N_2}}$. The proposition follows, since $\|X_1f\|_{L^2(\mathcal P)}\le C\sup_{\mathcal P}|X_1f|$.
\end{proof}

\begin{proof}[Proof of \cref{thm:cmain}(b)]
Let $\phi=\|f\|_{L^2}$, and note that $\delta_k\le\epsilon_1/k\le1$. Let $\theta=(N_*+1)/N_2$ as in \cref{prop:lin}. We choose $N_2>N_*+1$ so large and $\theta'\in(0,1)$ so small that $\theta\le\vartheta$, $(1-\theta)(1-\theta')>\frac12$ and $(1-\theta)/(\theta+\theta'-\theta\theta')\ge\sigma$. Since $\cN^\infty$ is bounded in every $C^j$ and $f$ is supported in $\overline{\Omega_0}$, Sobolev embedding and interpolation give $\|f\|_{C^j}\le C_{j,\theta'}\phi^{1-\theta'}$ for every $j$, and $\|f\|_{C^{N_2}}\le C$. We bound the term $k^{-3/2}\|f\|_{C^{m''}}$ of \cref{eq:xray} by $k^{-1}\|f\|_{C^{m''}}$ and treat it in the same way as $k^{-1}\|f\|_{C^2}$. Then \cref{prop:lin} and \cref{eq:xray} give
\[
\phi\le C\bigl(\delta_k+k^{-1}\phi^{1-\theta'}+\phi^{2-2\theta'}\bigr)^{1-\theta}
\le C\delta_k^{1-\theta}+Ck^{-(1-\theta)}\phi^{q}+C\phi^{p},
\]
with $q=(1-\theta')(1-\theta)<1$ and $p=(2-2\theta')(1-\theta)$, which is larger than $1$. Hence \eqref{eq:small} gives $C\phi^p\le C\kappa(k)^{p-1}\phi\le\phi/4$ for all sufficiently large $k$. By Young's inequality, $Ck^{-(1-\theta)}\phi^{q}\le\phi/4+C'k^{-(1-\theta)/(1-q)}$, where $1-q=\theta+\theta'-\theta\theta'$. Hence
\[
\phi\le C\delta_k^{1-\theta}+Ck^{-(1-\theta)/(\theta+\theta'-\theta\theta')} .
\]
Since $\theta\le\vartheta$ and $\delta_k\le1$, we have $\delta_k^{1-\theta}\le\delta_k^{1-\vartheta}$, and the claim follows from the choice of $N_2$ and $\theta'$. Only the lower bound on $k$ and the constant in the estimate depend on $\vartheta,\sigma$, while the threshold $\epsilon_1$ remains fixed.
\end{proof}

\subsection{Proof of \texorpdfstring{Theorem~\ref{thm:cmain}(a)}{part (a)}}\label{sec:aproof}
The higher norms of $f$ in \cref{eq:xray} are multiplied by powers of $k^{-1}$. Since the assumption of part (a) does not control them, we can only interpolate between $\|f\|_{L^2}$ and the bounds of the class, and this does not give an estimate that is uniform for arbitrarily small $f$. We therefore interpolate only when $\|f\|_{L^2}$ is at least of order $k^{-1}$. For smaller differences we use the integral equation for the field, which yields a comparison of the pairings that is linear in $f$ up to a quadratic error.

For $n\in\cN^\infty$ and $\beta\in\mathcal P$ we fix the packets $a=\phi^{\rm in}_\beta$ and $b=\phi^{\rm out}_{\Sigma_n(\beta)}$, where $\Sigma_n$ is the scattering relation of $n$. For any medium $\tilde n$ we write $U_{\tilde n}(a)(x)=\int_{\partial\Omega}\tilde G(x,\eta)a(\eta)\dd S(\eta)$, where $\tilde G$ is the Green function of $\tilde n$, and $\mathsf P(\tilde n)=k^2\langle\mathcal S_k[\tilde n]a,b\rangle$, where $\mathcal S_k[\tilde n]$ is the single-layer operator of $\tilde n$. The packets $a$ and $b$ belong to $n$ and do not change with $\tilde n$. For a continuous function $h$ supported in $\overline{\Omega_0}$ let
\[
 \mathsf D_{n,\beta}(h)=2k^4\int_{\Omega_0}n\,h\,U_n(a)\,U_n(\bar b)\dd x,\qquad X_nh(\beta)=\int_\gamma h\dd s,
\]
where $\gamma$ is the ray of $n$ with incoming data $\beta$.

The following lemma shows that $\mathsf D_{n,\beta}$ is the linear part of the pairing and that, to leading order in $k$, it is a multiple of the X-ray transform.

\begin{lemma}\label[lemma]{lem:exact}
There are $C,k_*>0$, depending only on $\cN^\infty$, such that for $n,\tilde n\in\cN^\infty$, $\beta\in\mathcal P$ and $k\ge k_*$, with $h=\tilde n-n$,
\begin{equation}\label{eq:exact}
 |\mathsf D_{n,\beta}(h)|\le Ck\|h\|_\infty,\qquad
 |\mathsf P(\tilde n)-\mathsf P(n)-\mathsf D_{n,\beta}(h)|\le Ck^2\|h\|_\infty^2 .
\end{equation}
The first bound holds for every continuous $h$ supported in $\overline{\Omega_0}$. Moreover, there are complex numbers $\mathsf H_{n,\beta}$, depending on $k$, with $C^{-1}\le|\mathsf H_{n,\beta}|\le C$, such that for every real $h\in C_c^\infty(\Omega_0)$
\begin{equation}\label{eq:linpart}
 \sup_{n\in\cN^\infty,\,\beta\in\mathcal P}\bigl|k^{-1}\mathsf D_{n,\beta}(h)-i\mathsf H_{n,\beta}X_nh(\beta)\bigr|\le C_hk^{-1/4}
\end{equation}
for all $k$ larger than a number depending on $h$.
\end{lemma}

\begin{proof}
\emph{Step 1: the fields in the interior.} We first show that
\begin{equation}\label{eq:intfield}
 \|U_n(a)\|_{L^2(\Omega_0)}+\|U_n(\bar b)\|_{L^2(\Omega_0)}\le Ck^{-3/2}.
\end{equation}
The conjugate packet $\bar b$ is the incoming packet at the exit point of $\gamma$ whose tangential momentum is the negative of the tangential exit momentum of $\gamma$. By \cref{lem:packet}, this momentum has modulus at most $\max(r_0,|\zeta_0|)\le r_0'=1-\epsilon_*$, so that \cref{lem:packet} applies to $\bar b$ as well as to $a$. In $\Omega_0$ the approximate solution \cref{eq:wapprox} consists only of the beam along $\gamma_-$, which is bounded by $Ck^{-1}e^{-ck|Y|^2}$ on each branch. The normal coordinates along the ray are nondegenerate, with uniform bounds, and the ray can therefore be divided into a bounded number of pieces on each of which they are injective in a tube of fixed width. Different pieces may overlap, but it suffices to estimate them separately. Integration over the transverse variables shows that the square of the $L^2$ norm of the beam is at most $Ck^{-2}k^{-1}$. By \cref{eq:interr} the difference between the field and the beam is $O(k^{-6})$ in $L^2(\Omega_0)$, and \cref{eq:intfield} follows.

\emph{Step 2: the exact formula.} By the equations for the two Green functions,
\[
 U_{\tilde n}(a)-U_n(a)=\mathcal R_{\tilde n}\bigl[k^2(2nh+h^2)U_n(a)\bigr]=\mathcal R_n\bigl[k^2(2nh+h^2)U_{\tilde n}(a)\bigr].
\]
By the first equality, \cref{lem:res} and \cref{eq:intfield}, this difference is bounded in $L^2(\Omega_0)$ by $Ck^{-1/2}\|h\|_\infty$. We pair the second expression with $b$ on $\partial\Omega$ and use the reciprocity $G(x,y)=G(y,x)$ to obtain
\[
 \mathsf P(\tilde n)-\mathsf P(n)=k^4\int_{\Omega_0}(2nh+h^2)\,U_{\tilde n}(a)\,U_n(\bar b)\dd x .
\]
The first bound in \cref{eq:exact} follows from \cref{eq:intfield} and the Cauchy--Schwarz inequality. For the second one we drop the term with $h^2$, which is bounded by $Ck^4\|h\|_\infty^2k^{-3}$, and replace $U_{\tilde n}(a)$ by $U_n(a)$, which produces an error of at most $Ck^4\|h\|_\infty k^{-1/2}\|h\|_\infty k^{-3/2}$.

\emph{Step 3: the linear part.} We determine the linear part by comparing \cref{eq:exact} with the expansion of \cref{lem:phase} for the small perturbation $th$ of $n$. Let $h\in C_c^\infty(\Omega_0)$ be real and fixed, and put $t=k^{-5/4}$. With this choice the quadratic error in \cref{eq:exact} and the error $O(k^{-1/2})$ of the expansion are both small compared with $kt=k^{-1/4}$, the scale of the linear term. The media $n+th$ with $n\in\cN^\infty$ belong, for large $k$, to a class of the form $\cN^\infty$ with constants that depend only on $\cN^\infty$ and $h$. Thus \cref{eq:exact} applies to the pair $n,n+th$, with a constant depending on $h$. We also use Step 1 of the proof of \cref{lem:phase}, which concerns a single medium and does not require the threshold condition. It gives
\[
 \mathsf P(n+th)-P^{\rm dir}_k=e^{ik(L_t+z_t\cdot d_t)}F_0(\mathfrak b_t;W_t)+O_h(k^{-1/2}),
\]
where $(y_*,\zeta_*)=\Sigma_n(\beta)$ is the center of the packet $b$, $L_t$ is the travel time of the ray of $n+th$ with incoming data $\beta$, $y_t$ is its exit point, and $z_t$ and $d_t$ are the projections of $\zeta_*$ and $y_*-y_t$ onto the tangent plane at $y_t$. Here $\mathfrak b_t$ and $W_t$ are the quantities $\mathfrak b$ and $W$ of that step for the medium $n+th$ and the packet $b$. The exit data depend smoothly on $t$, so that $|W_t|\le C_hk^{1/2}t$ is small, as required in that step. Let $\mathsf H_{n,\beta}$ be the main term at $t=0$, where $d_0=0$ and $W_0=0$. For fixed $n$, $\beta$ and $k$ this leading term is independent of $h$. By the transversality of the exit and \cref{prop:beam}(iii), its modulus is bounded from above and below.

The first variation of the optical length gives $\frac{\dd}{\dd t}L_t|_{t=0}=X_nh(\beta)+\zeta_*\cdot\dot y$, where $\dot y$ is the derivative of $y_t$ at $t=0$, and the derivative of $z_t\cdot d_t$ at $t=0$ is $-\zeta_*\cdot\dot y$. The two endpoint terms cancel, and the phase changes by $tX_nh(\beta)+O_h(t^2)$. The quadratic form $q$ changes by $O_h(kt^2)$, and by \cref{lem:coef} the central amplitude and the determinant change by $O_h(t)$. Since $P^{\rm dir}_k$ is the same for $n$ and $n+th$, we conclude that
\[
 \mathsf P(n+th)-\mathsf P(n)=ikt\mathsf H_{n,\beta}X_nh(\beta)+O_h\bigl((kt)^2+kt^2+t+k^{-1/2}\bigr).
\]
By \cref{eq:exact} the left side equals $t\mathsf D_{n,\beta}(h)+O_h(k^2t^2)$. We divide by $kt=k^{-1/4}$ and obtain \cref{eq:linpart}.
\end{proof}

\begin{proof}[Proof of \cref{thm:cmain}(a)]
Suppose that the assertion fails for some $\Lambda$. Then there are $k_j\to\infty$ and pairs $n_{1,j},n_{2,j}\in\cN^\infty$ with differences $f_j$, whose data differences $\delta_j$ at the frequency $k_j$ satisfy $k_j\delta_j\le\epsilon_1$, such that
\[
 \|f_j\|_{C^1}\le\Lambda\phi_j,\qquad \phi_j:=\|f_j\|_{L^2}>j\delta_j .
\]
By \cref{prop:threshold}, $\phi_j\to0$. Since $\cN^\infty$ is compact, we may assume that $n_{1,j}$ and $n_{2,j}$ converge in every $C^l$ to the same $n\in\cN^\infty$. The functions $v_j=f_j/\phi_j$ are bounded in $C^1$ and supported in $\overline{\Omega_0}$. After passing to a further subsequence they converge uniformly to a continuous function $v$ supported in $\overline{\Omega_0}$ with $\|v\|_{L^2}=1$, and either $k_j\phi_j\ge c>0$ for all $j$ or $k_j\phi_j\to0$. We show that $X_nv=0$ on $\mathcal P$ in both cases.

If $k_j\phi_j\ge c$, we use \cref{eq:xray}. As $\cN^\infty$ is bounded in every $C^l$, Sobolev embedding and interpolation give $\|f_j\|_{C^{m''}}\le C\phi_j^{3/4}$. Dividing \cref{eq:xray} by $\phi_j$ we obtain
\[
 \sup_{\mathcal P}|X_{n_{1,j}}v_j|\le C\bigl(\delta_j/\phi_j+k_j^{-1}\phi_j^{-1/4}+\phi_j^{1/2}\bigr)\to0 .
\]
The rays depend continuously on the medium and $v_j\to v$ uniformly, and hence $X_nv=0$ on $\mathcal P$.

If $k_j\phi_j\to0$, we apply \cref{lem:exact} with $n_{2,j}$ in place of $n$ and $\tilde n=n_{1,j}$. We have $|\mathsf P(n_{1,j})-\mathsf P(n_{2,j})|\le Ck_j\delta_j$, and therefore, by \cref{eq:exact},
\[
 \sup_{\beta\in\mathcal P}k_j^{-1}|\mathsf D_{n_{2,j},\beta}(v_j)|\le C\delta_j/\phi_j+Ck_j\phi_j\|v_j\|_\infty^2\to0 .
\]
Let $h\in C_c^\infty(\Omega_0)$ be real. The expression $k_j^{-1}\mathsf D_{n_{2,j},\beta}(v_j-h)-i\mathsf H_{n_{2,j},\beta}X_{n_{2,j}}(v_j-h)(\beta)$ is bounded by $C\|v_j-h\|_\infty$, with $C$ independent of $h$. Together with \cref{eq:linpart} for the fixed function $h$ this yields
\[
 \limsup_{j\to\infty}\,\sup_{\mathcal P}|X_{n_{2,j}}v_j|\le C\|v-h\|_\infty .
\]
Since $v$ is continuous and vanishes on $\partial\Omega_0$, the right side can be made arbitrarily small by the choice of $h$, and we find again that $X_nv=0$ on $\mathcal P$.

The rays with incoming data outside $\mathcal P$ do not meet $\overline{\Omega_0}$. Thus the geodesic X-ray transform of $v/n$ with respect to $g_n$ vanishes on all rays. By \cref{lem:nt}(ii) the spheres centered at the origin are strictly convex, and they fill $\overline\Omega$ except for the origin. The geodesic X-ray transform is therefore injective on $L^2(\Omega)$ by the corollary to the main theorem of \cite{UV}. It follows that $v=0$, which contradicts $\|v\|_{L^2}=1$.
\end{proof}

\begin{remark}\label[remark]{rem:conseq}
\Cref{thm:cmain}(b) also gives the stability of the lens data. As $\cN^\infty$ is bounded in every $C^l$, interpolation gives $\|f\|_{C^j}\le C\|f\|_{L^2}^{1-\theta'}$ for all $j$ and $\theta'\in(0,1)$, so that the estimate of part (b), applied with other values of $\vartheta$ and $\sigma$, holds for the $C^j$ norm of $f$ as well, with constants depending also on $j$. The travel times and the exit data of the two media satisfy $|L_1-L_2|+|\Sigma_1-\Sigma_2|\le C\|f\|_{C^1}$ on $\mathcal P$, as was shown in the estimate of $\Theta_1$ in the proof of \cref{lem:phase}, and they coincide for the remaining rays, which do not meet $\overline{\Omega_0}$. Hence, for $k$ large and $k\delta_k\le\epsilon_1$,
\[
 \sup\bigl(|L_1-L_2|+|\Sigma_1-\Sigma_2|\bigr)\le C\bigl(\delta_k^{\,1-\vartheta}+k^{-\sigma}\bigr),
\]
where $C$ depends only on $\cN^\infty$, $\vartheta$ and $\sigma$. For nontrapping metrics as in \cite[Theorem 1.2]{CKSU}, a sufficiently small normalized difference of the Dirichlet-to-Neumann maps implies that the lens data differ by at most $Ck^{-1/2}$. The authors also expect H\"older stability.
\end{remark}

\section{Far-field data}\label{sec:far}

To extend \cref{thm:cmain} to far-field measurements, we bound the near-field operator in terms of the far-field operator. The comparison through spherical harmonic expansions is classical; see, e.g., \cite[Section 5]{WH17} for the electromagnetic case. For a single scattered wave, Rondi and Sini \cite{RS15} bounded the near field at high frequency by the far-field pattern with explicit dependence on the frequency. Their estimate applies on spheres that are sufficiently large compared with the scatterer. It is of Lipschitz type up to a remainder, which is the norm of the scattered field on a smaller sphere multiplied by an exponentially small factor. Here we need such a bound on $\partial\Omega$ for the difference of two operators, with a remainder proportional to the difference of the media.

For a direction $d\in S^2$ let $u(\cdot;d)=e^{ikd\cdot x}+u^s(\cdot;d)$ be the solution of $(\Delta+k^2n^2)u=0$ in $\R^3$ with $u^s$ radiating. Then $u^s(x;d)=\frac{e^{ik|x|}}{|x|}\bigl(A(\hat x,d;k)+O(|x|^{-1})\bigr)$ as $|x|\to\infty$, where $A$ is the scattering amplitude or far-field pattern \cite[Theorem 2.6]{CK}. Let $\mathcal A_k$ be the operator with kernel $A(\theta,\omega;k)$ on $L^2(S^2)$, let $G^s=G-\Phi_k$ be the scattered part of the Green function, and put
\[
 \delta_k^\infty:=\|\mathcal A_k^{(1)}-\mathcal A_k^{(2)}\|_{L^2(S^2)\to L^2(S^2)} .
\]

\begin{theorem}[far-field data]\label{thm:far}
\Cref{thm:cmain} holds with $\delta_k$ replaced by $\delta_k^\infty$, with a smaller threshold $\epsilon_1'$ in place of $\epsilon_1$, which depends only on $\cN^\infty$, and with larger $k(\Lambda)$, $k(\vartheta,\sigma)$, $C_\Lambda$ and $C$.
\end{theorem}

\begin{remark}\label[remark]{rem:2d}
We compare \cref{thm:far} with the two-dimensional examples of \cite[Corollary~1.1]{QXZZ26}. Let $0<\beta<1$, and let $e_K$ denote the supremum over $k\in[K^\beta,K]$ of the $L^2(S^1\times S^1)$ norm of the difference of the far-field patterns of two media. It is shown there that no estimate of the form $\|n_1-n_2\|_{L^2}\le C(e_K^\theta+K^{-p})$ with $0<\theta<1$ and $p>0$ can hold uniformly, even for pairs of media that converge to the same smooth medium satisfying the analogue of (NT). In dimension three the operator norm $\delta_K^\infty$ does not exceed the corresponding quantity, since it is bounded by the Hilbert--Schmidt norm. \Cref{thm:far} therefore gives such an estimate for all these $\theta$ and $p$ from data at the single frequency $k=K$, provided that $K$ is large and $K\delta_K^\infty\le\epsilon_1'$. The dimension enters our proof through the results of \cite{SUV,UV}, which use that the X-ray transform localized near a convex surface is elliptic in dimension three and higher.
\end{remark}

For the proof of \cref{thm:far} we compare the two kinds of data. We write $S_r=\partial B_r$.
\begin{lemma}[near and far field]\label[lemma]{lem:far}
Let $n_1,n_2$ satisfy {\rm(B)} and {\rm(NT)}. There are $C,c>0$, depending only on $r_0$ and the parameters in {\rm(B)} and {\rm(NT)}, such that for $k\ge1$
\[
\delta_k\le C\delta_k^\infty+Ce^{-ck}\|n_1-n_2\|_{L^2(\Omega)}.
\]
\end{lemma}

\begin{proof}
Fix two radii $r_0<\varrho<r_*<1$ depending only on $r_0$.

\emph{Step 1: expansions.} Let $h_l$ be the spherical Hankel function of the first kind, and let $\{Y_L\}$, $L=(l,j)$, be a real orthonormal basis of spherical harmonics. For fixed $y$ with $|y|>r_0$, the function $G^s(\cdot,y)$ is a radiating solution of the Helmholtz equation in $\{|x|>r_0\}$. It therefore has an expansion in $h_l(k|x|)Y_L(\hat x)$ which converges uniformly on compact subsets \cite[Theorem 2.15]{CK} and, by interior elliptic estimates, with all derivatives. By reciprocity $G(x,y)=G(y,x)$, its coefficients are radiating solutions in $y$. Expanding them again, we obtain for $|x|,|y|>r_0$
\[
G^s(x,y)=\sum_{L,L'}t_{LL'}\,h_l(k|x|)\,h_{l'}(k|y|)\,Y_L(\hat x)\,\overline{Y_{L'}(\hat y)} .
\]
As $|x|\to\infty$, we have $G(x,y)=\frac{e^{ik|x|}}{4\pi|x|}\bigl(u(y;-\hat x)+O(|x|^{-1})\bigr)$, and $h_l(t)=(-i)^{l+1}t^{-1}e^{it}(1+O(t^{-1}))$. If we project onto each pair of spherical harmonics before taking the two far-field limits, first in $x$ and then in $y$, we get
\[
A(\theta,\omega)=\frac{4\pi}{k^2}\sum_{L,L'}(-i)^{l+l'+2}\,t_{LL'}\,Y_L(-\omega)\,\overline{Y_{L'}(\theta)} .
\]
The angular coefficients of $G^s(r\cdot,r\cdot)$ are $g_{LL'}(r)=t_{LL'}h_l(kr)h_{l'}(kr)$. Let $a_{LL'}$ be the coefficient of $Y_L(\omega)Y_{L'}(\theta)$ in $A(\theta,\omega)$. Since $Y_L(-\omega)=(-1)^lY_L(\omega)$, the change of direction only contributes a sign, and $a_{LL'}=\frac{4\pi}{k^2}\epsilon_l\epsilon'_{l'}t_{LL'}$ with unimodular factors. Hence
\begin{equation}\label{eq:farnear}
g_{LL'}(1)=\frac{1}{4\pi}\,\bar\epsilon_l\bar\epsilon'_{l'}\,\bigl(k\,h_l(k)\bigr)\bigl(k\,h_{l'}(k)\bigr)\,a_{LL'} .
\end{equation}
The coefficient matrix of the far-field operator is the transpose of $(a_{LL'})$ and has the same operator norm. In what follows we use differences of the matrices, since the free kernel cancels.

\emph{Step 2: the multiplier.} Put $\nu=l+\frac12$, $v(x)=xh_l(x)$ and $F(x)=|v(x)|^2$. From $v''+(1-l(l+1)/x^2)v=0$ we obtain
\[
 F'''+4\bigl(1-l(l+1)x^{-2}\bigr)F'+4l(l+1)x^{-3}F=0 .
\]
The recurrence $h_{l+1}=(2l+1)h_l/x-h_{l-1}$, starting with $xh_0=-ie^{ix}$ and $xh_1=-(1+i/x)e^{ix}$, shows that $F$ is a polynomial in $x^{-1}$ of degree $2l$ with constant term one. By the differential equation, the odd coefficients vanish and
\[
 F(x)=\sum_{j=0}^l c_j x^{-2j},\qquad c_0=1,\qquad
 \frac{c_j}{c_{j-1}}=\left(1-\frac1{2j}\right)
       \bigl(\nu^2-(j-\tfrac12)^2\bigr).
\]
In particular, $F$ is nonincreasing. Replacing the last factor by $\nu^2$ and using the binomial series, we find that
\[
 (k|h_l(k)|)^2\le(1-\nu^2/k^2)^{-1/2}\le(1-r_*^2)^{-1/2}
 \quad\text{if }\nu\le r_*k .
\]
Let $P$ be the orthogonal projection onto $\nu\le r_*k$. On the block $P(a_{LL'})P$ both diagonal multipliers in \cref{eq:farnear} have norm at most $(1-r_*^2)^{-1/4}$, and the corresponding block of $\mathcal S_k^{(1)}-\mathcal S_k^{(2)}$ is therefore bounded by $C\delta_k^\infty$ in the operator norm. For the remaining entries we bound the operator norm by the Hilbert--Schmidt norm.

\emph{Step 3: the evanescent part.} Comparing with the sphere of radius $\varrho$, we have
\[
g_{LL'}(1)=g_{LL'}(\varrho)\,\frac{h_l(k)}{h_l(k\varrho)}\,\frac{h_{l'}(k)}{h_{l'}(k\varrho)}.
\]
By the monotonicity in Step 2, $|h_l(k)/h_l(k\varrho)|\le\varrho\le1$ for all $l$. We claim that there are $C,\tilde c>0$ with
\begin{equation}\label{eq:evan}
|h_l(k)/h_l(k\varrho)|\le Ce^{-\tilde c\nu}\qquad\text{for }\nu>r_*k .
\end{equation}
Take $0<\alpha<1$ with $1-\alpha^2>(\varrho/r_*)^2$, and put $m=\lfloor\alpha\nu\rfloor$ and $b_j=c_j(k\varrho)^{-2j}$. For large $\nu$ we have $m\le l$, and for $1\le j\le m$
\[
 \frac{b_j}{b_{j-1}}\ge(1-1/(2j))(1-\alpha^2)(r_*/\varrho)^2 .
\]
The right side is bounded below by a fixed $\lambda>1$ for $j\ge j_0$ and by a positive constant for the remaining finitely many indices. Thus $\sum_{j<m/2} b_j\le C\lambda^{-m/2}b_m$. For $j\ge m/2$ we use $\varrho^{2j}\le\varrho^m$ and obtain
\[
 \left|\frac{h_l(k)}{h_l(k\varrho)}\right|^2
 =\varrho^2\frac{\sum_{j=0}^l b_j\varrho^{2j}}{\sum_{j=0}^l b_j}
 \le C(\lambda^{-m/2}+\varrho^m).
\]
This proves \eqref{eq:evan} after enlarging $C$ for bounded $\nu$.

For entries outside the block $P(a_{LL'})P$ we have $\max(\nu,\nu')>r_*k$ with $\nu'=l'+\frac12$, so \cref{eq:evan} gives $|g_{LL'}(1)|\le Ce^{-\tilde cr_*k}|g_{LL'}(\varrho)|$. Applied to the differences, this bounds the Hilbert--Schmidt norm of the remaining part by
$Ce^{-\tilde cr_*k}\|G^s_1-G^s_2\|_{L^2(S_\varrho\times S_\varrho)}$. Here we use that the $L^2(S^2\times S^2)$ norm of $G^s(\varrho\,\cdot,\varrho\,\cdot)$ is $\varrho^{-2}$ times its norm in $L^2(S_\varrho\times S_\varrho)$.

\emph{Step 4: an interior bound.} It remains to estimate the last norm by the $L^2$ norm of the difference of the indices. For $y\in S_\varrho$ we have
\[
 G_2(\cdot,y)=\Phi_k(\cdot-y)+R_2(k)\big(k^2(n_2^2-1)\Phi_k(\cdot-y)\big).
\]
Since the distance from $y$ to $\overline{\Omega_0}$ is $\varrho-r_0>0$, the source in parentheses has $L^2$ norm at most $Ck^2$. By \eqref{ptwise} with $F=0$ we obtain $\|G_2(\cdot,y)\|_{L^\infty(\Omega_0)}\le Ck^3$, and consequently
\[
 \|k^2(n_1^2-n_2^2)G_2(\cdot,y)\|_{L^2(\Omega_0)}
 \le Ck^5\|n_1-n_2\|_{L^2(\Omega)} .
\]
Applying $R_1(k)$ to this source gives $G_1-G_2$, in which the free singularities cancel. A second application of \eqref{ptwise} bounds its values on $S_\varrho$ by $Ck^6\|n_1-n_2\|_{L^2(\Omega)}$, and the factor $k^6$ is absorbed by the exponential in Step 3.
\end{proof}

\begin{proof}[Proof of \cref{thm:far}]
Write $f=n_1-n_2$. By \cref{lem:far},
\[
 k\delta_k\le Ck\delta_k^\infty+Cke^{-ck}\|f\|_2 .
\]
We choose $\epsilon_1'$ so that $C\epsilon_1'\le\epsilon_1/2$ and then take $k$ so large that $2CM_0|\Omega|^{1/2}ke^{-ck}\le\epsilon_1/2$. Thus $k\delta_k^\infty\le\epsilon_1'$ implies the threshold condition in \cref{thm:cmain}. In part (a) of that theorem we increase $k(\Lambda)$ to absorb $CC_\Lambda e^{-ck}\|f\|_2$. In part (b) we use $\|f\|_2\le2M_0|\Omega|^{1/2}$ and subadditivity of the power $1-\vartheta$, by which the extra term is $O(e^{-c(1-\vartheta)k})=O_{\vartheta,\sigma}(k^{-\sigma})$.
\end{proof}

This argument requires full-aperture data, since the multipliers in \cref{eq:farnear} act on the spherical harmonic coefficients, and it does not apply when the aperture is limited.

\begin{remark}\label[remark]{rem:smatrix}
The threshold condition can be expressed by the scattering operator $\mathsf S_k=I+\frac{ik}{2\pi}\mathcal A_k$, which is unitary on $L^2(S^2)$ since $n$ is real; see \cite[Section~8.4]{CK}. We have $k\delta_k^\infty=2\pi\|\mathsf S_k^{(1)}-\mathsf S_k^{(2)}\|$, and the condition in \cref{thm:far} therefore requires that the norm of the difference of the scattering operators be at most $\epsilon_1'/(2\pi)$, a bound that does not depend on the frequency. In \cite{Nic} the corresponding condition is that this norm does not tend to $2$. Moreover, $\|\mathcal A_k\|\le4\pi/k$, and \cref{lem:far} gives $\delta_k\le C/k$ for all $n_1,n_2\in\cN^\infty$ and all large $k$. For two fixed distinct media the right sides of both estimates in \cref{thm:cmain} thus tend to zero as $k\to\infty$, and neither estimate can hold without a condition on $k\delta_k$.
\end{remark}

\begin{remark}\label[remark]{rem:directions}
In part (a) of \cref{thm:cmain}, it suffices that the normalized differences $f/\|f\|_{L^2}$, $f\ne0$, belong to a fixed compact subset of $C(\overline\Omega)$. The Lipschitz constant and the lower bound on $k$ may depend on this set, but the threshold is unchanged. Indeed, in the proof in \cref{sec:aproof} the relative $C^1$ bound serves only to give a uniformly convergent subsequence of the normalized differences, while the bounds for higher derivatives follow by interpolation from those of the class. By the Arzel\`a--Ascoli theorem one may therefore replace $C^1$ by $C^{0,\alpha}$ for any fixed $0<\alpha<1$, with the constant and the lower bound on $k$ depending also on $\alpha$. The same holds for \cref{thm:far} by \cref{lem:far}.

A bound on $\|f\|_\infty/\|f\|_{L^2}$ alone does not suffice for either near-field or far-field data. Take a nonzero real $\chi\in C_c^\infty(\Omega_0)$ and compare $1$ with $1+t_jh_j$ at $k=j$, where $t_j=e^{-j^2}$ and $h_j(x)=\chi(x)\cos(j^2x_1)$. For all large $j$ these media belong to a single class $\cN^\infty$, since $t_jh_j\to0$ in every $C^m$, and $\|h_j\|_{L^2}\to\|\chi\|_{L^2}/\sqrt2$.

Let $u_0$ be the field of a point source on $\partial\Omega$ or an incident plane wave, and let $u$ be the corresponding total field in the perturbed medium. The difference of the data kernels is
\[
 2j^2t_j\int_{\Omega_0} B(x,z)h_j(z)u_0(z)\dd z+O(j^4t_j^2),
\]
where $B(x,z)=\Phi_j(x-z)$ for the near field and $B(x,z)=e^{-ijx\cdot z}/(4\pi)$ for the far field. Indeed, the volume potential with kernel $\Phi_j$ is uniformly bounded on $L^\infty(\Omega_0)$, and $j^2((1+t_jh_j)^2-1)=O(j^2t_j)$. Thus the integral equation gives $u-u_0=O(j^2t_j)$ there. Since $\partial\Omega$ is separated from the support of $\chi$, the fourth derivative of $B(x,z)\chi(z)u_0(z)$ in $z_1$ is uniformly $O(j^4)$ in both cases. Four integrations by parts give $O(j^{-4})$ for the integral. Thus $\delta_j+\delta_j^\infty=O(j^{-2}t_j)$ by the Hilbert--Schmidt bound. Hence both threshold conditions hold for large $j$, whereas $\|f\|_{L^2}$ is of order $t_j$, and no Lipschitz estimate can hold.
\end{remark}

\section{A numerical example}\label{sec:num}

We check the phase formula of \cref{lem:phase} numerically for beams that pass through a caustic. Consider the radial medium $n^2=1+Q\chi(r)e^{-r^2/\sigma^2}$ with $\sigma=0.22$, where $\chi=1$ for $r\le0.90$, $\chi=0$ for $r\ge0.95$, and $\chi=(1+\exp(1/(1-t)-1/t))^{-1}$ with $t=(r-0.90)/0.05$ in between. For $Q=0.5$ the medium satisfies (NT), with $\min(rn)'\approx0.895$, but the exit angle is not a monotone function of the angle of incidence $\alpha$ measured from the inward normal. The signed angle from the antipode of $\eta_0$ to the exit point has a maximum of about $0.0422$ at $\alpha\approx0.1009$. The second derivative there is about $-13.3$, so that this ray leaves $\Omega$ at a fold of the caustic. The value $0.02$ of this angle, for instance, is taken for $\alpha\approx0.0336$ and $\alpha\approx0.1529$, and hence more than one ray joins the same pair of boundary points.

The rays are computed by an eighth-order Dormand--Prince method. The pairings are obtained from the partial wave expansion of the Green function, where the radial equation is solved by Numerov's method with step $0.95/9600$ and the series is truncated at $l=\lceil1.25k\rceil+20$. The Gaussian packets are restrictions to the sphere of exponentials with complex directions, so that their expansions are given by the addition formula.

To test the exit data, we computed the modulus of the pairing at $k=160$ and for $\alpha=0.3,0.2,0.1,0.05$ on a grid of exit angles and tangential momenta with spacing $0.04$ about the predicted values. Its maximum lies within one grid step of the prediction. Half the difference of the phases of the pairings at $k=162$ and $k=160$ gives the travel time modulo $\pi$, and it agrees with that of the rays up to $3.9\cdot10^{-4}$.

For the phase formula let $n_1$ be the medium with $Q=0.5$ and $n_2$ the one with $Q=0.5+\Delta Q$. The pairings of both media are evaluated at the exit data $\varsigma_1$ of $n_1$. The results are given in \cref{tab:phase}, where the last column is calculated before rounding. We use the full pairings $P_k[n_i]$ in the table, since here $|\eta_0-y_1|>1.96$ and the direct term, whose relative size is at most $e^{-k|\eta_0-y_1|^2/6}$ up to a factor of order $k$, is negligible.

\begin{table}[htbp]
\centering\small
\caption{Phase formula in a medium with a fold caustic near $\alpha=0.1$.}\label{tab:phase}
\begin{tabular}{cccccc}
\toprule
$k$ & $\Delta Q$ & $\alpha$ & $kX_1f$ & $\Arg(P_k[n_1]/P_k[n_2])$ & difference\\
\midrule
80 & 0.01 & 0.3 & $-0.0311$ & $-0.0329$ & $-0.0018$\\
80 & 0.01 & 0.2 & $-0.0799$ & $-0.0807$ & $-0.0007$\\
80 & 0.01 & 0.1 & $-0.1208$ & $-0.1081$ & $+0.0128$\\
80 & 0.01 & 0.05 & $-0.1311$ & $-0.1151$ & $+0.0160$\\
80 & 0.02 & 0.1 & $-0.2414$ & $-0.2159$ & $+0.0255$\\
80 & 0.02 & 0.05 & $-0.2619$ & $-0.2300$ & $+0.0319$\\
160 & 0.01 & 0.3 & $-0.0622$ & $-0.0635$ & $-0.0013$\\
160 & 0.01 & 0.2 & $-0.1599$ & $-0.1623$ & $-0.0024$\\
160 & 0.01 & 0.1 & $-0.2417$ & $-0.2273$ & $+0.0144$\\
160 & 0.01 & 0.05 & $-0.2622$ & $-0.2454$ & $+0.0168$\\
\bottomrule
\end{tabular}
\end{table}

In \cref{tab:phase} the difference between $kX_1f$ and the computed argument is at most $0.032$, also for the rays near the fold. For $\Delta Q=0.01$ and $\alpha=0.1$ and $0.05$ the error changes little when $k$ is doubled, while $kX_1f$ doubles, so that the relative error decreases from $10.6\%$ and $12.2\%$ to $6.0\%$ and $6.4\%$. When $\Delta Q$ is doubled, the error approximately doubles. Both observations are consistent with the bound for $\Theta$, in which the term $C\|f\|_{C^2}$ does not grow with $k$. If the step in Numerov's method is doubled and the series is truncated ten terms earlier, the computed arguments change by less than $6\cdot10^{-8}$. Since $k\delta_k$ was not computed, the example does not test the threshold condition.

\section{Concluding remarks}\label{sec:concl}

We have shown that in three dimensions, and in a class of smooth media satisfying (NT), the refractive index depends stably on the data at a single high frequency, also when the rays form caustics. The difference of the data has to be smaller than a fixed multiple of $k^{-1}$. In two dimensions the examples of \cite{QXZZ26} show that an estimate of the type of \cref{thm:cmain}(b) can fail for high-frequency data alone.

We have assumed bounds on all derivatives of the media and have not tried to weaken this assumption. It is an open question whether the exponent in \cref{thm:cmain}(b) can be taken equal to one without the assumption made in part (a). A condition on $k\delta_k$ cannot be avoided, as explained in \cref{rem:smatrix}, but we do not know how large $\epsilon_1$ can be taken. The case of simple media, in which weaker assumptions suffice, will be treated separately.

\appendix
\section{Gaussian beams and the proof of \texorpdfstring{\cref{lem:packet}}{the wave-packet lemma}}\label[appendix]{sec:appB}
In this appendix we complete the proof of \cref{prop:beam} and prove \cref{lem:packet}. Throughout, $n\in\cN^\infty$, the beams have order $N_1=21$, and $w$, $P^{\rm dir}_k$, $B_k[n]$ and $e_k[n]$ are as in \cref{eq:wapprox,eq:Pparts,eq:edef}.

For the Helmholtz equation with a Gaussian-type source on a hypersurface, the construction of \cref{prop:beam} is given in \cite[Section 2]{LRRT}; see also \cite[Section 4]{BZ14}. There $M(t)$ satisfies a matrix Riccati equation along the ray. To solve it, we apply the linearized Hamilton flow for $(|p|^2/n^2-1)/2$ to the columns of $(I,M(0))^\top$ and write the two blocks as $X,Y$. Since the flow is symplectic,
$(X^*Y-Y^*X)/(2i)=\Ima M(0)$.
Differentiating the eikonal equation gives $M(0)\dot\gamma(0)=\dot p(0)$, which is real, so that the null space of $\Ima M(0)$ is the complex span of $\dot\gamma(0)$. Thus $X\mathsf h=0$ implies that $\mathsf h$ belongs to this span. But the flow carries the Hamilton vector at time $0$ to the one at time $t$, so that $X\dot\gamma(0)=\dot\gamma(t)\ne0$. Hence $X$ is invertible, $M=YX^{-1}$, and $\Ima M=(X^{-1})^*\Ima M(0)X^{-1}$ is positive on the transverse plane. If the ray intersects itself, $v$ is defined on an abstract tubular neighborhood and pushed forward to $\R^3$ as a sum over local branches. Uniform constants for Gaussian beams on manifolds are also constructed in \cite[Section 6]{MSS24}.

\emph{Uniformity of the constants.} By \cref{lem:nt}, the rays in $B_2$ have a common time bound $T_*$. Consider the compact closure of the media in $C^{m-1}$, $m\ge N_1+6$, and of the initial data with the prescribed bounds. Since the linearized flow and the successive transport systems on $[0,T_*]$ depend continuously on these parameters, $\|X^{-1}\|$ and the transverse Taylor coefficients, with two time derivatives, are bounded, and the least transverse eigenvalue of $\Ima M$ has a positive minimum. Taylor's formula then gives a common tube width, and by \cref{prop:beam}(iii) $|a_0|$ is bounded below for our data. In the following proof the source is treated as in \cite[Sections 2.1 and 4]{LRRT}, keeping the tangential phase at entry.

\begin{proof}[Proof of \cref{lem:packet}]
Let $u$ be the extension of $\mathcal S_k\phi^{\rm in}$ to $\R^3$, $u(x)=\int_{\partial\Omega}G(x,\eta)\phi^{\rm in}(\eta)\dd S$. Then $(\Delta+k^2n^2)u=-\phi^{\rm in}\,\delta_{\partial\Omega}$ and $[\partial_\nu u]:=\partial_\nu u|_{\rm ext}-\partial_\nu u|_{\rm int}=-\phi^{\rm in}$. Write $\phi^{\rm in}=e^{ik\tau^{\rm in}}$ with $\tau^{\rm in}(\eta)=\zeta_0\cdot(\eta-\eta_0)+\frac i2|\eta-\eta_0|^2$.

\emph{Step 1: initial data of two beams.} Near $\eta_0$ we have $n=1$. For the rays $\gamma_\pm$ and the directions $\omega_\pm$ of \cref{sec:packets} we determine Taylor polynomials at $\eta_0$ of phases $\tau_\pm$ such that $\tau_\pm|_{\partial\Omega}=\tau^{\rm in}$ and the eikonal equation $\nabla\tau_\pm\cdot\nabla\tau_\pm=1$ holds to order $N_1$. Thus $\partial_\nu\tau_\pm=\pm\mathsf s$ on $\partial\Omega$, where $\mathsf s=\sqrt{1-\nabla_T\tau^{\rm in}\cdot\nabla_T\tau^{\rm in}}$ is a complex square root equal to $\sqrt{1-|\zeta_0|^2}\ge c(\epsilon_*)>0$ at $\eta_0$, and hence $\nabla\tau_\pm(\eta_0)=\omega_\pm$. Since $\partial\Omega$ is noncharacteristic for $\tau_\pm$, the higher normal derivatives are then determined order by order from the eikonal equation. Differentiating this equation, where $n=1$, gives $D^2\tau_\pm\,\omega_\pm=0$, and therefore $D^2\tau_\pm(\eta_0)$ is determined by its restriction to $T_{\eta_0}\partial\Omega$: for a tangent vector $t$ with projection $t_\perp$ onto $\omega_\pm^\perp$, $t^{\top}D^2\tau_\pm t=t_\perp^{\top}D^2\tau_\pm t_\perp$. By the condition $\tau_\pm|_{\partial\Omega}=\tau^{\rm in}$, the imaginary part of the tangential Hessian is $I$, because the curvature terms are real. Every vector of $\omega_\pm^\perp$ is the projection $t_\perp$ of a tangent vector $t$ with $|t|\ge|t_\perp|$, and hence $\Ima D^2\tau_\pm(\eta_0)$ is positive definite on $\omega_\pm^\perp$ with lower bound $1$. Its upper bound depends on $\epsilon_*$.

For the amplitudes let $a^\pm=\sum_{j\ge0}a_j^\pm k^{-1-j}$ and require on $\partial\Omega$, as Taylor series at $\eta_0$, that $a_j^+=a_j^-$ and that the jump conditions
\[
2i\mathsf s\,a_0^\pm=-1,\qquad 2i\mathsf s\,a_j^\pm+\partial_\nu a_{j-1}^+-\partial_\nu a_{j-1}^-=0\quad(j\ge1)
\]
hold, where $\partial_\nu a_{j-1}^\pm$ are given by the transport equations. These identities are imposed through degree $d_j$ at index $j$. Since $d_{j-1}=d_j+2$, the nonzero normal speeds determine the remaining normal derivatives recursively. In particular $a_0^\pm(\eta_0)=i/(2\sqrt{1-|\zeta_0|^2})$. None of these data depends on the medium.

\emph{Step 2: approximate solution.} By \cref{prop:beam} we obtain beams $v_\pm=e^{ik\tau_\pm}\sum_ja_j^\pm k^{-1-j}$ along $\gamma_\pm$. By \cref{lem:nt}(i), the length of $\gamma_-$ in $B_2$ is uniformly bounded, and after leaving $\overline\Omega$ this ray is an outgoing straight line which does not return, while $\gamma_+$ does not enter $\Omega$. With the cutoffs fixed in \cref{sec:packets}, the function $w$ is defined by \cref{eq:wapprox}. The rays are continued backwards from $\eta_0$ to $t=-\delta'$ with a small $\delta'>0$, so that the tubes, on which the ray parameter runs over $[-\delta',T]$, contain points on both sides of $\partial\Omega$ near $\eta_0$. We take $T$ so large that the entire final disk lies outside $\operatorname{supp}\chi$, and the tube so thin that the initial disk at $-\delta'$ lies strictly on the side removed by the corresponding indicator. Then the truncation of the tubes at their ends produces no additional source terms. As in \cref{sec:packets}, $\mathbf 1_\pm$ act only on the parts of the tubes with $t\approx0$. Since $\mathbf 1_-$ equals $1$ where $t\ge\delta'$, the definition is not affected if $\gamma_-$ later returns near $\eta_0$ or intersects itself.

The cutoffs and the normal extension in the definition of $H_0$ are fixed independently of $n$. Put $h_0:=(\psi_+v_+-\psi_-v_-)|_{\partial\Omega}$ on the piece of $\partial\Omega$ near $\eta_0$. Where the cutoffs $\psi_\pm$ differ, $h_0$ carries a factor $e^{-ck\delta^2}$. Since $\tau_\pm|_{\partial\Omega}-\tau^{\rm in}=O(|\eta-\eta_0|^{N_1+2})$ and $a_j^+-a_j^-=O(|\eta-\eta_0|^{d_j+1})$ on the boundary, and since $|e^{ik\tau^{\rm in}}|=e^{-k|\eta-\eta_0|^2/2}$, we have $|\partial^\alpha h_0|\le C_\alpha k^{|\alpha|-(N_1+1)/2}$. Since $H_0$ extends $h_0$ and is cut off in the normal direction, $w$ is continuous across $\partial\Omega$ and
\[
(\Delta+k^2n^2)w=-(\phi^{\rm in}+h_1)\,\delta_{\partial\Omega}+E_1+E_2 .
\]
Here $h_1$ is a function on $\partial\Omega$ which collects the mismatch in the jump condition and satisfies $\|h_1\|_{L^\infty}\le Ck^{2-(N_1+1)/2}$. To see this, let $r=|\eta-\eta_0|$. The Taylor remainders of the amplitudes are controlled by $k^{-j}r^{d_j+1}e^{-ckr^2}\le Ck^{-(N_1+1)/2}$, the normal derivative of the last amplitude, which is not matched, carries the factor $k^{-1-\lfloor N_1/2\rfloor}$, and $H_0$ contributes at most one derivative of $h_0$. The term $E_1$ is supported in $B_2$ and consists of the error of \cref{prop:beam}, the contribution of $H_0$ and the commutators with the tubular cutoffs. Since the commutators are supported where $\dist\ge\delta/2$, they are exponentially small, and altogether $\|E_1\|_{L^\infty}\le Ck^{3-(N_1+1)/2}$. For $N_1=21$ the error of the beams themselves is $O(k^{-10})$, because in terms of the transverse distance $r$ the eikonal equation contributes at most $Ckr^{22}e^{-ckr^2}$, the transport equations $Ck^{-j}r^{21-2j}e^{-ckr^2}$, and the Laplacian of the last amplitude $Ck^{-11}$. Finally, $E_2=[\Delta,\chi](\psi_-v_-+\psi_+v_+)$ is supported in the shell $\frac32\le|z|\le2$ near the two rays.

\emph{Step 3: remainder.} The function $u-w$ is outgoing and satisfies $(\Delta+k^2n^2)(u-w)=h_1\delta_{\partial\Omega}-E_1-E_2$. We estimate the contribution of each source to its values at $\xi\in\partial\Omega$.

(a) The contribution of $h_1$ is $-\mathcal S_kh_1$. From $G(\cdot,\eta)=\Phi_k(\cdot-\eta)+R(k)\bigl(k^2(n^2-1)\Phi_k(\cdot-\eta)\bigr)$ and \cref{ptwise} we get $|G(\xi,\eta)|\le\frac{1}{4\pi|\xi-\eta|}+Ck^3$, and hence $|\mathcal S_kh_1(\xi)|\le Ck^3\|h_1\|_{L^\infty}$.

(b) By \cref{ptwise}, the contribution of $E_1$ is bounded by $Ck\|E_1\|_{L^\infty}$.

(c) For $E_2$ we first estimate the free-space field $v=\Phi_k*E_2$, which at $x\in\overline\Omega$ is $\int\Phi_k(x-z)e^{ik\tau_\pm(z)}b(z)\dd z$, where $b$ is the amplitude of $E_2$ along the respective beam. Near the ray, $\Rea\nabla\tau_\pm=e+O(\dist(z,\gamma_\pm))$ with $e$ the direction of the ray. The points of the ray in the shell have the form $p+te$ with $t\ge\frac12$, where $p\in\partial\Omega$ is the exit point of $\gamma_-$ or $\eta_0$. At a point $z$ of this ray with $|z|\ge3/2$, both $e$ and $(z-x)/|z-x|$ have radial component at least $(|z|-1)/(|z|+1)$, where for $e$ we use that $e\cdot p\ge0$. Let $\Upsilon(z)=|x-z|+\tau_\pm(z)$ be the complex phase. Since $\nabla\tau_\pm=e$ on the ray and varies by $O(\tilde\delta)$ at distance at most $\tilde\delta$ from the ray, $|\nabla\Upsilon|$ is bounded below on $\{\dist(z,\gamma_\pm)\le\tilde\delta\}$ for a sufficiently small fixed $\tilde\delta$, and we take the tube radius $\delta\le\tilde\delta$. We integrate by parts with the operator $\frac{\overline{\nabla\Upsilon}\cdot\nabla}{ik|\nabla\Upsilon|^2}$. The whole complex phase is kept in the exponent, so that no exponential factor appears in the amplitude. Each step gains $k^{-1}$, and the field and its gradient are thus $O(k^{-M'})$ on $\overline\Omega$ for every $M'$. As $R(k)E_2=v+R(k)(k^2(n^2-1)v)$, \eqref{ptwise} bounds the corrected field and its boundary gradient by $O(k^{4-M'})$.

With $N_1=21$ and $M'$ large we obtain $\sup_{\xi\in\partial\Omega}|u(\xi)-w(\xi)|\le Ck^{-4}$.

The bound \cref{eq:interr} is obtained in the same way. For $x\in\Omega_0$ and $\eta\in\partial\Omega$, reciprocity gives $G(x,\eta)=G(\eta,x)=\Phi_k(\eta-x)+R(k)\bigl(k^2(n^2-1)\Phi_k(\cdot-x)\bigr)(\eta)$, and \cref{ptwise} with the $L^2$ source $k^2(n^2-1)\Phi_k(\cdot-x)$ gives $|G(x,\eta)|\le Ck^3$. Since $\|h_1\|_{L^\infty}=O(k^{-9})$, the term $\mathcal S_kh_1$ is $O(k^{-6})$ in $\Omega_0$. By \cref{lem:res} the contribution of $E_1$ is $O(k^{-9})$ in $L^2(\Omega_0)$, and that of $E_2$ is $O(k^{-M'})$ for every $M'$ by (c).

\emph{Step 4: the boundary values.} On $\partial\Omega$ only the entry and exit branches of the tube contribute to $w$. At entry the Taylor remainders in Step 2 give a pointwise error $O(k^{-1-N_1/2})$ in the direct beam, and since $\|\phi^{\rm out}\|_1\le Ck^{-1}$, the error in $P^{\rm dir}_k$ is $O(k^{-N_1/2})$. The exit contribution is $B_k[n]$ by definition, and Step 3 contributes at most $Ck^2k^{-4}k^{-1}$. Thus $|e_k[n]|\le Ck^{-3}$.

\emph{Step 5: the Gaussian integral at the exit point.} The exit direction $\omega_1$ of $\gamma_-$ satisfies $\omega_1\cdot\nu(y_1)\ge c_\nu>0$. Indeed, if the ray has entered $B_{r_0}$, then it is a straight line after leaving $B_{r_0}$ and $\omega_1\cdot\nu\ge\sqrt{1-r_0^2}$, and otherwise it is a chord and $\omega_1\cdot\nu=\sqrt{1-|\zeta_0|^2}$. Since $|\zeta_1|^2=1-(\omega_1\cdot\nu)^2$, this also gives $|\zeta_1|\le\max(r_0,|\zeta_0|)$. Near $y_1$ we parametrize $\partial\Omega$ by tangent-plane coordinates $t\in\R^2$, $\xi=y_1+t-\frac{|t|^2}{2}\nu+O(|t|^3)$. Then
\[
\tau_-(\xi)=L+\zeta_1\cdot t+\tfrac12t^{\top}\tilde Mt+O(|t|^3),\qquad\tilde M=M_{\rm ex}|_{T}-(\omega_1\cdot\nu)I ,
\]
with $M_{\rm ex}=D^2\tau_-(y_1)$. By \cref{prop:beam}(i), $\Ima M_{\rm ex}\ge c_M$ on $\omega_1^\perp$ and $\Ima M_{\rm ex}\omega_1=0$. For tangent vectors $t$ we therefore have $t^{\top}\Ima\tilde M\,t=t_\perp^{\top}\Ima M_{\rm ex}t_\perp\ge c_M|t_\perp|^2\ge c_Mc_\nu^2|t|^2$. In this orthogonal chart write $y=\xi(d)$, let $z$ be the projection of $\zeta$ onto the plane at $y_1$, and set $\delta\zeta=z-\zeta_1$. We compute the absolute error for all test packets, including those for which $\sqrt k\,|d|$ is large. For $y$ in the chart we have
\[
 \zeta\cdot(\xi(t)-y)=z\cdot(t-d)+O(|d|(|t|^2+|d|^2)),\qquad
 |\xi(t)-y|^2=|t-d|^2+O((|t|+|d|)^4).
\]
We replace the phase by its quadratic part, the test factors by their planar expressions and $k\psi_-a^-$ times the surface density by $a_0^-(y_1)$, and denote the resulting pairing by $P^{\rm ex}_k[n]$. Interpolation between the exact and quadratic exponents shows that the error, including extension of the Gaussian integral to the plane, is bounded by
\[
 Ck\int_{\R^2}e^{-ck(|t|^2+|t-d|^2)}
 \bigl(k^{-1}+|t|+k(|t|+|d|)^3+k(|t|+|d|)^4\bigr)\dd t
 \le Ck^{-1/2}.
\]
Indeed, with $s=\sqrt k\,t$ and $D=\sqrt k\,d$, all polynomial factors in $s,D$ are absorbed by the Gaussian uniformly in $D$. Outside a fixed neighborhood of $y_1$ the two centers are separated, and we set $P^{\rm ex}_k[n]=0$ there with exponentially small error.

After removal of $a_0^-(y_1)e^{ik(L+z\cdot d)}$ the leading integral is
\[
k\int_{\R^2}e^{ik[(\zeta_1-z)\cdot t+\frac12t^{\top}\tilde Mt]-\frac k2|t-\delta y|^2}\dd t=\frac{2\pi}{\sqrt{\det(I-i\tilde M)}}\,\exp\bigl(-k\,q(\delta y,\delta\zeta)\bigr),
\]
where $\delta y=d$ and $q=\frac12\bigl(|\delta y|^2-b^{\top}B^{-1}b\bigr)$ with $B=I-i\tilde M$ and $b=\delta y-i\,\delta\zeta$. 

To see that $\Rea q$ is positive definite, note first that the modulus of the integral is at most $k\int e^{-\frac k2[t^{\top}\Ima\tilde Mt+|t-\delta y|^2]}\dd t=Ce^{-k\,m(\delta y)}$ with $m(\delta y)=\frac12\delta y^{\top}(I-(I+\Ima\tilde M)^{-1})\delta y\ge c_1|\delta y|^2$. Taking logarithms and letting $k\to\infty$ at fixed offsets, we obtain $\Rea q\ge c_1|\delta y|^2$ for all $(\delta y,\delta\zeta)$. For $\delta y=0$ we have $\Rea q=\frac12\delta\zeta^{\top}\Rea(B^{-1})\delta\zeta$, where $\Rea(B^{-1})=(\Rea B+\Ima B(\Rea B)^{-1}\Ima B)^{-1}\ge c_2I$. Hence, if $\Rea q(\delta y,\delta\zeta)=0$, then $\delta y=0$ by the first bound and $\delta\zeta=0$ by the second. By compactness, $\Rea q\ge c(|\delta y|^2+|\delta\zeta|^2)$ with $c$ depending only on $c_M$, $c_\nu$ and $\|\tilde M\|$. Also $|\det(I-i\tilde M)|\le C$, and $|a_0^-(y_1)|\ge c$ by \cref{prop:beam}(iii).

This gives the two estimates for $P^{\rm ex}_k[n]$, namely $|P^{\rm ex}_k[n](\eta_0,\zeta_0;\Sigma(\eta_0,\zeta_0))|\ge c_*$ and $|P^{\rm ex}_k[n](\eta_0,\zeta_0;y,\zeta)|\le Ce^{-c_*k\dist((y,\zeta),\Sigma(\eta_0,\zeta_0))^2}$ for some $c_*>0$. At $\Sigma(\eta_0,\zeta_0)$ the argument of $P^{\rm ex}_k[n]$, taken modulo $2\pi$ here and below, equals $kL+\alpha_0$ with $\alpha_0=\arg\bigl(a_0^-(y_1)/\sqrt{\det(I-i\tilde M)}\bigr)$.

Since $B_k[n]=P^{\rm ex}_k[n]+O(k^{-1/2})$ uniformly in $(y,\zeta)$ by the bound above, these properties carry over to $B_k[n]$. At $\Sigma(\eta_0,\zeta_0)$ its modulus is at least $c_*/2$ for $k$ large and $\arg B_k[n]=\arg P^{\rm ex}_k[n]+O(k^{-1/2})$, while for all $(y,\zeta)$ its modulus is at most $Ce^{-c_*k\dist((y,\zeta),\Sigma(\eta_0,\zeta_0))^2}+Ck^{-1/2}$. Replacing $c_*$ by $c_*/2$ and recalling the bound for $e_k[n]$ from Step 4, we obtain the lemma.
\end{proof}

\section{Comparison of the beams of two media}\label[appendix]{sec:appC}
In this appendix we prove \cref{lem:coef,lem:elip}. For the second lemma we compare the errors $u_i-w_i$ of the beam approximations for the two media by means of the Helmholtz equation satisfied by their difference. We keep the notation of the proof of \cref{lem:packet} in \cref{sec:appB}, with $N_1=21$, and mark the objects of the medium $n_i$ by an index $i$.

\begin{proof}[Proof of \cref{lem:coef}]
The initial frames of the two rays coincide, and $\dot{\mathsf t}_i$ involves only first derivatives of $n_i$, so that by Gronwall's inequality the rays and the frames at equal times differ by $O(\|f\|_{C^1})$. The coefficients $\mathsf c_i$ solve ordinary differential equations along the ray, namely the Riccati equation and linear equations, with coefficients involving at most $N_1+5$ derivatives of $n_i$ on the ray and initial values independent of the medium. On $[0,T_*]$ we collect the ray, frame and coefficient variables in $Z_i$. Since the rays stay in a fixed compact set and the beam coefficients have the uniform bounds of \cref{prop:beam}, subtracting the equations gives
\[
 |\dot Z_1-\dot Z_2|\le C\bigl(|Z_1-Z_2|+\|f\|_{C^{N_1+5}}\bigr),
\]
where the derivatives of the two indices are compared first at the same point and then along the two rays, using one further bounded derivative of the background. The initial values coincide, so that Gronwall's inequality gives \cref{eq:coefflip} for $r=0$. The derivatives in $t$ are estimated by differentiating the equations, where each differentiation costs one more derivative of $f$.
\end{proof}

\begin{proof}[Proof of \cref{lem:elip}]
If $\|f\|_{C^{m''}}\ge k^{-2}$, the claim follows from $|e_k[n_i]|\le Ck^{-3}$. We assume from now on that $\|f\|_{C^{m''}}<k^{-2}$.

\emph{Step 1: reduction to the remainders $u_i-w_i$.} The beam $v_+$ along the outgoing straight line $\gamma_+$ lies in the region where $n_1=n_2=1$ and is the same for both media, and so are the Taylor data at $\eta_0$, the correction $H_0$, the function $h_1$ and $P^{\rm dir}_k$. The same is true for the part $w^{\rm dir}$ of $w|_{\partial\Omega}$, because the coefficients of the beam solve ordinary differential equations along the ray, and up to the point where the ray enters $B_{r_0}$ these equations do not depend on the medium. The rays $\gamma_{-,1}$ and $\gamma_{-,2}$ coincide until they enter $B_{r_0}$, and by Gronwall's inequality $\|\gamma_{-,1}-\gamma_{-,2}\|_{C^1}\le C\|f\|_{C^1}\le Ck^{-2}$. By \cref{eq:edef} and Step 4 of the proof of \cref{lem:packet}, $e_k[n_i]$ is the sum of $k^2\langle u_i-w_i,\phi^{\rm out}_{y,\zeta}\rangle$ and of $k^2\langle w^{\rm dir},\phi^{\rm out}_{y,\zeta}\rangle-P^{\rm dir}_k$, where the latter does not depend on the medium. Hence, with $\mathsf W=(u_1-w_1)-(u_2-w_2)$,
\begin{equation}\label{eq:eW}
|e_k[n_1]-e_k[n_2]|\le k^2\sup_{\partial\Omega}|\mathsf W|\,\|\phi^{\rm out}_{y,\zeta}\|_{L^1(\partial\Omega)}\le Ck\sup_{\partial\Omega}|\mathsf W| .
\end{equation}
By Step 3 of the proof of \cref{lem:packet}, $\mathsf W$ is outgoing and
\[
(\Delta+k^2n_1^2)\mathsf W=-(E_{1,1}-E_{1,2})-(E_{2,1}-E_{2,2})-k^2(n_1^2-n_2^2)(u_2-w_2),
\]
where $E_{1,i}$, $E_{2,i}$ are the terms $E_1$, $E_2$ for the medium $n_i$. The source $h_1\delta_{\partial\Omega}$ cancels.

\emph{Step 2: the beams of the two media in common coordinates.} We use the coordinates $\Psi_i$ of \cref{lem:coef} and derive from \cref{eq:coefflip} a comparison at a fixed point $x$. The transverse cutoffs are supported strictly inside the coordinate tubes. Since the frame is orthogonal to the velocity, the maps $\Psi_i$ are invertible on sufficiently short time intervals with uniformly bounded inverses, and by compactness finitely many such intervals, chosen in the same way for both media, suffice. Since $\|\gamma_{-,1}-\gamma_{-,2}\|_{C^1}\le Ck^{-2}$, both inverses exist on the smaller patches $U$ covering the cutoff supports. Applying the uniformly Lipschitz local inverse of $\Psi_1$ to $\Psi_1(t,\mathsf y)$ and $\Psi_2(t,\mathsf y)$, we see that the inverse coordinates differ by at most $C\|f\|_{C^1}$. At self-intersections we compare each pair of branches separately and sum their contributions. Differentiating $\Psi_i\circ\Psi_i^{-1}={\rm Id}$, we obtain inductively the estimate \cref{eq:coefflip} for the inverse coordinates as well, using one additional bounded derivative of the background. Hence on each $U$,
\begin{equation}\label{eq:beamlip}
\|\tau_{-,1}-\tau_{-,2}\|_{C^r(U)}+\sum_{2j\le N_1}\|a^-_{j,1}-a^-_{j,2}\|_{C^r(U)}\le C\|f\|_{C^{N_1+5+r}},\qquad|\mathsf y_1(x)-\mathsf y_2(x)|\le C\|f\|_{C^1},
\end{equation}
where $\mathsf y_i(x)\in\R^2$ is the transverse coordinate of $x$ with respect to $\Psi_i$. In this argument the difference of the rays only has to be smaller than a fixed constant, so that \cref{eq:beamlip} holds whenever $\|f\|_{C^1}$ is smaller than a constant depending only on $\cN^\infty$.

Since $\psi_{-,i}=\psi_0(|\mathsf y_i|)$ with the same smooth radial cutoff, whose constant profile near zero removes any singularity of $|\mathsf y_i|$ there, the chain rule and the inverse coordinate estimates give $\|\psi_{-,1}-\psi_{-,2}\|_{C^r(U)}\le C\|f\|_{C^{N_1+5+r}}$. We localize by a partition of unity in the ray parameter, and the differences of its members, as functions of $x$, satisfy the same estimates. On the support of the derivatives of $\psi_{-,i}$ the distances to both rays are bounded below for large $k$. The exponentials are therefore exponentially small there and absorb all powers of $k$, while by the product rule and the identity for $e^E-e^{E_0}$ in Step 1 of the proof of \cref{lem:phase} the differences still contain the factor $\|f\|_{C^{m''}}$.

\emph{Step 3: the first source term.} In the difference $E_{1,1}-E_{1,2}$ the contributions of $H_0$ and of $v_+$ cancel. The terms supported where $|\mathsf y_i|\ge\delta/2$ carry a factor $e^{-ck\delta^2}$ and are treated in the same way. Up to these terms, $E_{1,i}=\chi\psi_{-,i}\,e^{ik\tau_{-,i}}g_i$ with $g_i=\sum_pk^{p}c_{p,i}$, a finite sum in which $c_{p,i}=\sum_{|\alpha|=r_p}\mathsf y_i^{\alpha}\,b_{\alpha,p,i}$ vanishes on the ray to the order $r_p$ and the $b_{\alpha,p,i}$ are smooth, and $p-r_p/2\le2-(N_1+1)/2$ by \cref{prop:beam}(ii). We apply Taylor's formula in $\mathsf y$ at fixed $t$ before changing coordinates. Transverse differentiation acts on the polynomials, on $n_i^2\circ\Psi_i$ and on the rational factors from $(D\Psi_i)^{-1}$, whose denominators are bounded away from zero in modulus. This involves at most $r_p\le N_1+1$ spatial derivatives of the index and at most two time derivatives of the coefficients in \cref{eq:coefflip}. The integral remainders $b_{\alpha,p,i}$ therefore differ there by $O(\|f\|_{C^{m''}})$, and they have uniformly bounded first derivatives. Changing coordinates by \cref{eq:beamlip} and subtracting the monomials, we obtain
\[
|c_{p,1}-c_{p,2}|\le C\|f\|_{C^{m''}}\bigl(|\mathsf y_1|+\|f\|_{C^1}\bigr)^{\max(r_p-1,0)},\qquad|c_{p,2}|\le C\bigl(|\mathsf y_1|+\|f\|_{C^1}\bigr)^{r_p} .
\]
For the exponentials we have $|e^{ik\tau_{-,1}}-e^{ik\tau_{-,2}}|\le k|\tau_{-,1}-\tau_{-,2}|\sup_{0\le\theta\le1}e^{-k\Ima\tau_\theta}$ with $\tau_\theta=\theta\tau_{-,1}+(1-\theta)\tau_{-,2}$, and $\Ima\tau_\theta\ge c\min(|\mathsf y_1|,|\mathsf y_2|)^2\ge\frac c2|\mathsf y_1|^2-C\|f\|_{C^1}^2$. The assumption $\|f\|_{C^1}\le k^{-2}$ implies that $e^{Ck\|f\|_{C^1}^2}\le C$ and $(|\mathsf y_1|+\|f\|_{C^1})^{r}e^{-\frac c2k|\mathsf y_1|^2}\le Ck^{-r/2}$. We write $e^{ik\tau_{-,1}}g_1-e^{ik\tau_{-,2}}g_2=e^{ik\tau_{-,1}}(g_1-g_2)+(e^{ik\tau_{-,1}}-e^{ik\tau_{-,2}})g_2$ and conclude that
\[
\|E_{1,1}-E_{1,2}\|_{L^\infty}\le C\,k^{4-(N_1+1)/2}\,\|f\|_{C^{m''}} .
\]

\emph{Step 4: the second source term.} In the shell $\frac32\le|z|\le2$ the $v_+$ terms cancel in the difference, and $E_{2,1}-E_{2,2}=e^{ik\tau_{-,1}}b_1-e^{ik\tau_{-,2}}b_2$, where $b_i$ is the amplitude of $E_{2,i}$ along $\gamma_{-,i}$. On the common tube the fundamental theorem of calculus gives
\[
E_{2,1}-E_{2,2}=e^{ik\tau_{-,1}}(b_1-b_2)+ik(\tau_{-,1}-\tau_{-,2})\,b_2\int_0^1e^{ik\tau_\theta}\dd\theta .
\]
The complex phases $|x-z|+\tau_\theta(z)$ have gradient $e_\theta-\omega+O(|\mathsf y_1|+\|f\|_{C^1})$, where $\omega=(x-z)/|x-z|$ and $e_\theta$ is a convex combination of the directions of the two rays. Hence the lower bound of Step 3(c) of the proof of \cref{lem:packet} holds uniformly in $\theta$, and $\Ima\tau_\theta\ge0$. Let $M'\ge1$ be an integer. Since the commutator differentiates a beam at most once, \cref{eq:beamlip} at order $M'+1$ shows that the amplitudes $b_1-b_2$ and $(\tau_{-,1}-\tau_{-,2})b_2$ and their derivatives of order at most $M'$ are bounded by $Ck^2\|f\|_{C^{N_1+6+M'}}$. After $M'$ integrations by parts, the free-space field $v=\Phi_k*(E_{2,1}-E_{2,2})$ is bounded on $\overline\Omega$ by $C_{M'}k^{3-M'}\|f\|_{C^{N_1+6+M'}}$.

\emph{Step 5: the third source term and conclusion.} By \cref{eq:interr} the third source term is bounded in $L^2$ by $Ck^{-4}\|f\|_{L^\infty}$. Write $F=E_{1,1}-E_{1,2}$ and $F_0=k^2(n_1^2-n_2^2)(u_2-w_2)$. By the equation in Step 1 and outgoing uniqueness,
\[
 \mathsf W=v+R_1(k)\bigl(F+F_0+k^2(n_1^2-1)v\bigr).
\]
We apply \eqref{ptwise} to the bounded source $F$ and the two interior $L^2$ sources and get
\[
\sup_{\partial\Omega}|\mathsf W|\le Ck\bigl(\|E_{1,1}-E_{1,2}\|_{L^\infty}+k^{-4}\|f\|_{L^\infty}+k^{5-M'}\|f\|_{C^{N_1+6+M'}}\bigr)+C_{M'}k^{3-M'}\|f\|_{C^{N_1+6+M'}} .
\]
With $N_1=21$, $M'=8$ and $m''=N_1+14=35$, every term on the right is at most $Ck^{-2}\|f\|_{C^{m''}}$, and the lemma follows from \cref{eq:eW}.
\end{proof}

\section{Proof of \texorpdfstring{\cref{prop:strip}}{the layer stripping proposition}}\label[appendix]{sec:appD}
In this appendix we prove \cref{prop:strip,cor:stripunif}. The local geodesic ray transform estimate of Uhlmann and Vasy \cite{UV} will be applied to $u/n$ for functions $u$ supported in the ball, since $\dd s_g=n\dd s$ for $g=n^2\dd x^2$. To compare the local integrals with $X_nu$, we label the rays by their incoming data on the outer sphere, even when they are tangent to an inner sphere.

\begin{proof}[Proof of \cref{prop:strip}]
Put $\mathfrak r=1-|x|$, $t_0=1-r_0-\epsilon_*/2$ and $S_a=\{\mathfrak r=a\}$. We work in a neighborhood of $n_0$ in which $n$ has a common positive lower bound and satisfies (NT) with $\mu/2$. Then the spheres are strictly convex by \cref{lem:nt}, and the part of a ray inside any of them is a single interval.

The foliation by spheres degenerates at the origin, and near it we shall use the stability estimate of \cite{SU04} for simple metrics. We therefore fix $4r_\flat<r_0$ so small that the metric is simple on $\overline B_{4r_\flat}$, uniformly for $n$ close to $n_0$ in $C^2$. This is possible, since after dilation the index $n(r_\flat z)/n(0)$ differs from one by $O(r_\flat)$ in $C^2(B_5)$. If we cut off the difference outside $B_4$ in $B_5$, the resulting metric satisfies (NT) with a fixed constant. Geodesic segments in $B_4$, parametrized by $[0,1]$, thus have initial velocities in a fixed ball, on which the differential of the exponential map is uniformly close to the identity. Hence the exponential map is injective, and by the convexity of the spheres minimizing curves with endpoints in the ball stay in it, so that the metric is simple. We put $T'=1-r_\flat$.

\emph{Step 1: the data on a local family of rays.}
For a unit covector over $|x|\le r_0+\epsilon_*/2$ let $\pi_-(x,p)$ be the incoming data on $\partial\Omega$ obtained by following the ray backwards. Since the exterior segments are straight, $|\zeta_0|\le r_0+\epsilon_*/2<r_0'$, and this strict margin persists on a slightly larger ball. The crossing of $\partial\Omega$ is uniformly transversal. On the unit cotangent bundle over the larger ball we may therefore use the incoming data $\beta$ and the time $\tau$ from entry as coordinates. The inverse is given by the flow, and the implicit function theorem at entry and \cref{lem:nt} give uniform bounds for both coordinate maps up to any prescribed finite order, if sufficiently many derivatives of $n$ are bounded.

Let $\chi$ be a cutoff in the larger ball equal to one on the smaller one, and write $S^*\Omega$ for the unit cotangent bundle of $g$. For integers $b\ge0$ we have
\begin{equation}\label{eq:lift}
 \|\chi(F\circ\pi_-)\|_{H^b(S^*\Omega)}\le C_b\|F\|_{H^b(\mathcal P)},\qquad
 \|X_nv\|_{H^b(\mathcal P)}\le C_b\|v\|_{H^b(\Omega)}
\end{equation}
for $v$ supported in $\overline B_{r_0+\epsilon_*/2}$. The first inequality is obtained by differentiating $\chi(x(\beta,\tau))F(\beta)$ and integrating over the bounded time interval. For the second, we lift $v/n$ to the bundle, express it in the same coordinates and integrate in $\tau$, where the upper time limit may be taken fixed since $v$ vanishes near the boundary and the rays do not return. The Cauchy--Schwarz inequality and the bounded Jacobians then give \eqref{eq:lift}, first for smooth functions and then by density.

\emph{Step 2: a strip estimate.}
Take $a\in[t_0,T']$. At $q\in S_a$ we apply the main theorem of \cite{UV} on $\{\mathfrak r\ge a\}$. This theorem provides a function $\tilde{\mathsf x}$ near $q$ with $\tilde{\mathsf x}(q)=0$ and $\dd\tilde{\mathsf x}(q)=-\dd\mathfrak r(q)$. For $c>0$ let $\mathsf x=\tilde{\mathsf x}+c$ and $O=\{\mathsf x>0,\ \mathfrak r\ge a\}$, which is a lens-shaped neighborhood of $q$ in $\{\mathfrak r\ge a\}$, and let $\widetilde{\mathcal M}_O$ consist of the unit covectors on the local geodesics in $O$ with endpoints on $S_a$. For $c>0$ sufficiently small, fixed $z>0$ and integers $s\ge0$, that theorem at order $s+1$ gives, for $u\in H^{s+1}(\Omega)$ supported in $\{\mathfrak r\ge a\}$,
\[
 \|e^{-z/\mathsf x}u/n\|_{H^s(O)}
 \le C_s\|I_g(u/n)\|_{H^{s+1}(\widetilde{\mathcal M}_O)} .
\]
Here $I_g$ integrates in metric arc length and the data norm is a restriction norm on the bundle. The weighted input has the required regularity since $e^{-z/\mathsf x}$ extends by zero smoothly across $\mathsf x=0$. By the support condition the portions of the full ray beyond the two endpoints do not contribute, and hence $\chi((X_nu)\circ\pi_-)$ extends these data. By \eqref{eq:lift} the right side is bounded by $C_s\|X_nu\|_{H^{s+1}(\mathcal P)}$. On a smaller patch where $\mathsf x>c/2$, multiplication by $ne^{z/\mathsf x}$ with a cutoff in $\mathsf x>c/3$ removes the weight.

By the remark following the main theorem of \cite{UV}, the constant is uniform for nearby layers, and as stated in the paragraph after that remark it is also uniform under small perturbations of the metric. No norm is specified there for the perturbation, but a neighborhood in the $C^\infty$ topology contains a $C^N$ ball for some $N$, which is all we need. We choose the lenses first for the reference metric, leaving a strict margin on the smaller patches, and finitely many such patches cover the compact family of layers. After shrinking the width by a common factor we obtain, for some $0<\delta<\min(r_\flat,\epsilon_*)$,
\begin{equation}\label{eq:layer}
 \|u\|_{H^s(a\le\mathfrak r\le a+\delta)}
 \le C_s\|X_nu\|_{H^{s+1}(\mathcal P)},\qquad
 \supp u\subset\{\mathfrak r\ge a\}.
\end{equation}
As in \cite{UV}, the lenses are chosen before the constants $C_s$, and only finitely many values of $s$ are used on them.

\emph{Step 3: successive layers.}
Set $t_j=t_0+j\delta/2$ and let $N_*$ be the least integer with $t_{N_*}\ge T'$. Write $A_j(s)=\|h\|_{H^s(\mathfrak r\le t_j)}$ in $\Omega$. We have $A_1(s)=0$, since $t_1<1-r_0$. For $1\le j<N_*$ we choose $\varphi_j$ supported in $\{\mathfrak r>t_{j-1}\}$ and equal to one on $\{\mathfrak r\ge t_j\}$, and apply \eqref{eq:layer} at $a=t_{j-1}$ to $\varphi_jh$. As $t_{j-1}+\delta=t_{j+1}$, $X_n(\varphi_jh)=X_nh-X_n((1-\varphi_j)h)$ and
$1-\varphi_j$ vanishes to all orders at $t_j$, it follows from \eqref{eq:lift} that
\[
 A_{j+1}(s)\le C_s\bigl(\|X_nh\|_{H^{s+1}(\mathcal P)}+A_j(s+1)\bigr).
\]
Taking $s=N_*-j$ successively, we obtain $A_{N_*}(1)\le C\|X_nh\|_{H^{N_*}(\mathcal P)}$.

\emph{Step 4: the center.}
Let $\varphi\in C_c^\infty(B_{2r_\flat})$ equal one on $B_{r_\flat}$ and put $u=\varphi h/n$. We apply \cite[Theorem 3]{SU04} to the scalar normal operator $N_g=I_g^*I_g$ with nested balls $B_{2r_\flat}\Subset B_{3r_\flat}$ and the simple extension fixed above. On the latter ball $N_gu$ is, up to a fixed smooth positive density, the integral over unit directions of $(X_n(\varphi h))\circ\pi_-$, because the ray meets the support only on its segment in the ball. Differentiation in local frames shows that integration over the compact fibers is bounded in $H^1$. Hence by \eqref{eq:lift},
\[
 \|h\|_{L^2(B_{r_\flat})}\le C\|N_gu\|_{H^1(B_{3r_\flat})}
 \le C\bigl(\|X_nh\|_{H^1(\mathcal P)}+A_{N_*}(1)\bigr).
\]
Together with Step 3 this suffices for the stated $H^{N_*+1}$ bound. The remark after \cite[Theorem 3]{SU04} gives local uniformity in a finite order topology. The intersection of this neighborhood with those for the finitely many lenses and orders $s\le N_*$ and for the flow bounds in Step 1 contains a $C^{N_0}$ ball about $n_0$ for some $N_0\ge N_*+3$.
\end{proof}

\begin{proof}[Proof of \cref{cor:stripunif}]
For each $\bar n\in\cN^\infty$, \cref{prop:strip} with $n_0=\bar n$ gives $N_*(\bar n)$, $N_0(\bar n)$, $\epsilon_2(\bar n)$ and $C(\bar n)$. The sets $\{n:\|n-\bar n\|_{C^{N_0(\bar n)}}<\epsilon_2(\bar n)\}$ are open in the $C^\infty$ topology and cover $\cN^\infty$, which is compact in this topology. It is enough to take a finite subcover, the largest of the corresponding numbers $N_*(\bar n_i)$ and the largest constant, since the $H^{N_*+1}$ norm increases with $N_*$.
\end{proof}

\section*{Acknowledgements}
\noindent\textit{Formal verification.} \Cref{thm:cmain,thm:far} have been formalized in Lean~4 with the library Mathlib \cite{LeanRepo}, assuming four published results: the lens rigidity theorem \cite[Theorem 1.4 and Corollary 6.1]{SUV}, the local stability estimate and the global injectivity of the geodesic X-ray transform \cite{UV}, and the stability estimate for simple metrics \cite[Theorem 3]{SU04}. The forms in which they are assumed differ in some details from the published ones, including a change of norm in the local estimate, and are described in the repository. The high-frequency part of the formal proof follows a different route, which uses only Gaussian beams of lowest order. The formalization therefore does not cover \cref{prop:beam,lem:packet,lem:phase,lem:coef,lem:elip,lem:exact}, nor does it cover \cref{rem:conseq,rem:smatrix,rem:directions} and the numerical example.

\medskip
\noindent\textit{Use of generative AI.} Generative AI tools were used in the preparation of this paper and of the formalization. The authors take full responsibility for its content.

\end{document}